\documentclass[10pt]{article}
\usepackage[T1]{fontenc}
\usepackage{lmodern,amsmath,amssymb,amsthm,mathtools,microtype,needspace}
\usepackage[a4paper,margin=28mm]{geometry}
\usepackage[colorlinks=true,linkcolor=blue!45!black,citecolor=blue!45!black,urlcolor=blue!45!black]{hyperref}
\usepackage{xcolor}
\hypersetup{pdftitle={Curvature decay and metric rigidity on complete noncompact Kahler manifolds},pdfauthor={Xu Pang, Yao Sha, Ren Xin-An}}
\newtheorem{theorem}{Theorem}[section]
\newtheorem{lemma}[theorem]{Lemma}
\newtheorem{proposition}[theorem]{Proposition}
\newtheorem{corollary}[theorem]{Corollary}
\theoremstyle{definition}
\newtheorem{example}[theorem]{Example}
\newtheorem{definition}[theorem]{Definition}
\theoremstyle{remark}
\newtheorem{remark}[theorem]{Remark}
\newtheorem*{remark*}{Remark}
\numberwithin{equation}{section}
\newcommand{\C}{\mathbb C}
\newcommand{\R}{\mathbb R}
\newcommand{\Levi}{\mathcal L}
\newcommand{\Bfull}{\mathcal B}
\newcommand{\BK}{\operatorname{BK}_{\mathrm{LW}}}
\newcommand{\Id}{\operatorname{id}}

\allowdisplaybreaks[1]
\begin{document}
\title{\bf Curvature decay and metric rigidity on complete noncompact K\"ahler manifolds}

\author{Pang Xu$^{a}$, Sha Yao $^b$ and Xin-An Ren$^c$\\
\small  $^a$School of Mathematical Sciences, Guizhou Normal University, Guiyang 550025, China\\
\small $^b$School of Mathematics and Information Science, Henan Polytechnic University, Jiaozuo 454003, China\\
 \small $^c$Department of Mathematics, China University of Mining and Technology, Xuzhou 221116, China}

\date{}
\maketitle
\begin{abstract}
We prove that, under intrinsic bounds of order $(1+r)^{-2}$ on
holomorphic sectional curvature, a complete K\"ahler metric on a
noncompact complex manifold is uniquely determined by its positive
unnormalized holomorphic sectional curvature $Q$. The bounds are
two-sided for the given metric, whereas a Hermitian metric with the
same $Q$ need only satisfy a lower bound of this order in its own
distance. On $\C$, we construct two complete nonisometric metrics
with the same $Q$ whose holomorphic sectional curvatures have lower
bounds of order $(1+r)^{-3}$ and upper bounds of order $(1+r)^{-2}$.
These metrics are not even uniformly equivalent. For two complete
K\"ahler metrics with the same $Q$, however, rigidity persists if
the upper bounds remain of order $(1+r)^{-2}$ and the lower bounds
of that order are weakened by a single logarithmic factor.
The proofs combine length comparison with Schwarz estimates obtained
from logarithmic distance cutoffs and weighted gradient--Hessian
exhaustions. We also give a compactness criterion for slowly decaying
positive holomorphic sectional curvature and prove comparison and
rigidity results under negative curvature bounds in every complex
dimension.
\end{abstract}

\section{Introduction}
We study when equality of curvature determines metrics on complete
noncompact complex manifolds.
On a compact K\"ahler manifold, Calabi's uniqueness theorem determines
a K\"ahler metric from its Ricci form within a fixed K\"ahler class
\cite{Calabi57,Yau77}. The proof uses K\"ahler potentials and uniqueness
for the complex Monge--Amp\`ere equation.
Write $H_g$ for the holomorphic sectional curvature of a metric $g$.
Kulkarni \cite{Kulkarni74} proved that, for K\"ahler
metrics on a connected complex manifold $M$ with $\dim_{\C}M\ge2$,
if $H_g=H_h$ on every nonzero tangent vector, then either $g=h$
or the common holomorphic sectional curvature is constant.
Our approach to metric rigidity uses Schwarz estimates.

The Schwarz--Pick theorem says that holomorphic self-maps of the
unit disk decrease the Poincar\'e metric.
Ahlfors \cite{Ahlfors38} extended this comparison to negatively curved
Riemann surfaces, and Yau \cite{Yau78} obtained a higher-dimensional
version with a complete K\"ahler domain manifold.
Royden \cite{Roy80} replaced the target bisectional curvature bound
by a holomorphic sectional curvature bound in the K\"ahler setting.
Related estimates and equality results appear in \cite{CCL79,Ni19,CN22}.
Tosatti \cite{Tosatti07} extended the Schwarz lemma to almost
Hermitian manifolds, with further developments in \cite{YZ19,Tang21,Yu22}.

Applied to identity maps, Schwarz estimates compare metrics on a
fixed complex manifold. Ni \cite[Theorem~1.4 and its application]{Ni21}
used such an estimate to show that two complete K\"ahler metrics $g,h$ satisfying
$-C_q\le H_q\le-c_q<0$ for $q=g,h$, with constants $C_q\ge c_q>0$,
are uniformly equivalent: $L^{-1}g\le h\le Lg$ for some $L\ge1$.
For positive curvature on a \emph{compact} complex manifold,
Xiong--Yang--Yau \cite[Corollaries~1.4 and~1.6]{XYY} proved that
Hermitian metrics satisfying $Q_g=Q_h>0$ must be equal, where $Q$
denotes holomorphic sectional curvature before normalization.
Their Schwarz lemma for Hermitian holomorphic bundles, applied to the
identity bundle map in both directions, yields this rigidity.

On a complete noncompact manifold, however, $Q_g=Q_h>0$ need
not imply even uniform equivalence, as the metrics on $\C^n$
($n\ge1$) in
Example~\ref{prop:larger-power-failure} show.
To state our curvature bounds, let $R^q$ denote the Chern curvature
of a Hermitian metric $q$ and set
\[
 Q_q(v)=R^q(v,\bar v,v,\bar v),\qquad
 H_q(v)=\frac{Q_q(v)}{|v|_q^4}\quad(v\ne0).
\]
We call $Q_q$ the curvature quartic of $q$. All manifolds below are connected. We fix $o\in M$ and write
$r_q=d_q(o,\cdot)$.

On a complete noncompact K\"ahler manifold $(M,g)$,
Proposition~\ref{prop:compactness-threshold} rules out a positive
function $a$ such that $H_g(x,v)\ge a(x)$ for every $x\in M$ and
every nonzero $v\in T_x^{1,0}M$, and $r_g(x)^2a(x)\to\infty$
as $r_g(x)\to\infty$.
Lower bounds $c(1+r_g)^{-p}$ with $0\le p<2$ are therefore excluded.
At $p=2$ the curvature bounds are compatible with noncompactness,
and we obtain the following rigidity theorem.

\begin{theorem}
\label{thm:hsc-critical}
Let $g$ be a complete K\"ahler metric and $h$ a Hermitian metric on
a complex manifold $M$. Suppose that $Q_g=Q_h$ and that there are
constants $C_g\ge c_g>0$ and $c_h>0$ such that
\begin{equation}\label{eq:hsc-critical-intro}
 \frac{c_g}{(1+r_g)^2}\le H_g\le\frac{C_g}{(1+r_g)^2},
 \qquad H_h\ge\frac{c_h}{(1+r_h)^2}
\end{equation}
in every nonzero direction. Then $g=h$.
\end{theorem}

Thus $Q_g$ determines $g$ uniquely among all Hermitian metrics $h$ on $M$
satisfying $H_h\ge c_h(1+r_h)^{-2}$ for some $c_h>0$. For the ordinary distance cutoff used by Ni \cite[Section~5]{Ni21},
making the error bound vanish in our tangent-bundle comparison forces
compactness, as shown in \eqref{eq:ordinary-common-bound} and the proof
of Proposition~\ref{prop:compactness-threshold}.
We instead use a logarithmic distance cutoff, which retains the factor
$(1+r_g)^{-2}$ in the cutoff estimate and contributes an additional
factor tending to zero in the global Schwarz comparison.
A length comparison supplies $h\le Lg$,
and two Schwarz comparisons on the same complete background $g$ give
$g=h$ (Section~\ref{sec:critical}).

Rigidity can fail if only the lower bounds in
Theorem~\ref{thm:hsc-critical} are weakened. For example, there are
complete metrics on $\C$ with $Q_g=Q_h>0$ and
$c_q(1+r_q)^{-3}\le H_q\le C_q(1+r_q)^{-2}$ for $q=g,h$,
which are neither uniformly equivalent nor isometric
(Example~\ref{prop:larger-power-failure}).

To treat weaker lower bounds, we adapt the use of exhaustion functions in
Schwarz estimates \cite{Roy80,Ni21,Yu22}. We control the complex
Hessian and squared gradient of an exhaustion by the function in
the curvature lower bound, so that the resulting cutoff error can
be made small compared with that bound.
A \emph{weighted gradient--Hessian exhaustion} for $g$ and a positive
continuous function $\sigma$ is a nonnegative continuous function
$\Psi$ with compact sublevel sets such that, at each $x$, there is a
local $C^2$ upper support $\widetilde\Psi\ge\Psi$ with
$\widetilde\Psi(x)=\Psi(x)$ and
\begin{equation}\label{eq:exhaustion-intro}
 (\Levi\widetilde\Psi)_x\le C\sigma(x)g_x,\qquad
 |\partial\widetilde\Psi|_g^2(x)\le C\sigma(x).
\end{equation}
Here $\Levi$ is the complex Hessian and $C$ is independent of $x$.
See Definition~\ref{def:weighted-exhaustion}.

\Needspace{6\baselineskip}
\begin{theorem}
\label{thm:weighted-single}
Let $g$ and $h$ be Hermitian metrics, not necessarily complete,
on a complex manifold $M$, with $Q_g=Q_h$. Suppose that $g$ admits a weighted gradient--Hessian
exhaustion for a positive continuous function $\sigma$, and that
$H_g(x,v)\ge c \sigma(x)$ for every nonzero direction, where $c>0$.
Then $g\le h$. If in addition $h\le Lg$ for a constant $L>0$, then
$g=h$.
\end{theorem}

The function $\log(1+r_g^2)$ in
Lemma~\ref{lem:log-distance-cutoff} satisfies
\eqref{eq:exhaustion-intro} with $\sigma=(1+r_g)^{-2}$.
Thus Theorem~\ref{thm:weighted-single} gives another proof of
Corollary~\ref{thm:critical-positive}, the Schwarz comparison used
to prove Theorem~\ref{thm:hsc-critical}.

To obtain concrete bounds beyond this case, we construct exhaustions
by radial integration. For each metric $q$, we take
$\Psi_q(x)=\int_0^{r_q(x)}t k_q(t)\,dt$.
The divergence condition below makes $\Psi_q$ proper, while
the remaining bounds control its derivatives
(Proposition~\ref{prop:radial-exhaustion}). We write $\Bfull_q$ for
the usual holomorphic bisectional curvature, with the conventions
of Section~\ref{sec:geometry}.

\begin{theorem}
\label{thm:weighted-symmetric}
Let $g,h$ be complete K\"ahler metrics on a complex manifold $M$, with $Q_g=Q_h$. For each
$q=g,h$, let $k_q:[0,\infty)\to(0,\infty)$ be $C^1$ and
nonincreasing, with
\begin{equation}\label{eq:profile-assumptions}
 \sup_{t\ge0}(1+t)^2k_q(t)<\infty,
 \qquad \int_1^\infty t k_q(t)\,dt=\infty.
\end{equation}
Suppose there are constants $c_q>0$ and $A_q\ge0$ such that
\begin{equation}\label{eq:weighted-positive-hypotheses}
 H_q(x,v)\ge c_q k_q(r_q(x)),\qquad
 \Bfull_q(x;Z,W)\ge-\frac{A_q}{(1+r_q(x))^2}
\end{equation}
for every $x\in M$ and all nonzero $v,Z,W\in T_x^{1,0}M$. Then $g=h$.
\end{theorem}

The integral criterion allows lower bounds that decay faster than
those in Theorem~\ref{thm:hsc-critical}.
For $k_q(t)=(1+t)^{-2}[\log(e+t)]^{-\alpha_q}$, the integral in
\eqref{eq:profile-assumptions} diverges when $0\le\alpha_q\le1$.
We obtain the following rigidity result using only holomorphic
sectional curvature bounds.

\begin{corollary}
\label{cor:weighted-sectionals}
Let $g,h$ be complete K\"ahler metrics on a complex manifold $M$, with $Q_g=Q_h$. For each
$q=g,h$, suppose that constants $c_q,C_q>0$ and exponents
$0\le\beta_q\le\alpha_q\le1$ satisfy
\begin{equation}\label{eq:weighted-log-bounds}
 \frac{c_q}{(1+r_q)^2[\log(e+r_q)]^{\alpha_q}}
 \le H_q\le
 \frac{C_q}{(1+r_q)^2[\log(e+r_q)]^{\beta_q}}
\end{equation}
in every nonzero direction. Then $g=h$.
\end{corollary}

Thus the lower bounds in Theorem~\ref{thm:hsc-critical} can be
weakened by a logarithmic factor for two complete K\"ahler metrics.
The range $\alpha_q\le1$ follows from the divergence condition in
\eqref{eq:profile-assumptions}. For $k_q(t)=(1+t)^{-p}$ with $p>2$,
that integral is finite, and the gradient bound itself rules out a
weighted gradient--Hessian exhaustion with weight $k_q(r_q)$ on a
complete noncompact manifold
(Remark~\ref{rem:gradient-integrability}).
Complete noncompact Riemann surfaces realizing the bounds in
Theorem~\ref{thm:hsc-critical} and
Corollary~\ref{cor:weighted-sectionals} are given in
Examples~\ref{ex:inverse-square-surface} and~\ref{ex:logarithmic-surface}.

Strengthening the upper bounds in Example~\ref{prop:larger-power-failure}
to order $(1+r_q)^{-3}$ restores uniform equivalence by
Proposition~\ref{prop:profile-equivalence}.
This length comparison applies to Hermitian metrics in every complex
dimension, requires no completeness assumption, and allows comparable
$|Q_g|$ and $|Q_h|$. More generally, the two-sided bounds for $|H_q|$
may be given by positive multiples of $k(r_q)$, where $k$ is a common
positive nonincreasing function satisfying \eqref{eq:profile-ratio}.

For complete K\"ahler metrics with $H_g=H_h<0$,
Section~\ref{sec:negative} proves comparison and
rigidity results in every complex dimension under constant two-sided
bounds or suitable decay bounds
(Corollary~\ref{cor:negative-weighted-equality}).
In complex dimension at least two, Kulkarni's theorem and Ni's sharp
comparison \cite[Theorem~1.4 and its application]{Ni21} give rigidity
without any additional decay assumption. Our comparison gives another
proof after Kulkarni's reduction to constant curvature
(Corollary~\ref{cor:negative-classical}).
For Riemann surfaces, however,
Example~\ref{ex:negative-common-curvature} gives complete metrics on
$\C$ with $H_g=H_h<0$ that are not uniformly equivalent.

Section~\ref{sec:geometry} gives curvature conventions and local
comparisons. Sections~\ref{sec:bundle} and~\ref{sec:critical} treat
ordinary and logarithmic cutoffs, respectively.
Section~\ref{sec:weighted} proves the weighted results, and
Section~\ref{sec:negative} treats negative curvature.

\section{Curvature and local support inequalities}\label{sec:geometry}
\subsection{Curvature conventions and polarization}
Hermitian forms are linear in their first argument:
$\langle Z,W\rangle_q=q_{i\bar j}Z^i\overline{W^j}$.
We use the associated real metric
$g_{\R}(X,Y)=2\operatorname{Re}\langle X^{1,0},Y^{1,0}\rangle_q$,
where $X^{1,0}=(X-\sqrt{-1}JX)/2$. Distances refer to this real metric.
For a real $C^2$ function $u$, write
\[
 \Levi u(v)=\partial\bar\partial u(v,\bar v)
 =u_{i\bar j}v^i\bar v^j.
\]
Thus $\Levi u(v)\le0$ at a local maximum. For a Hermitian holomorphic
vector bundle $(E,G)$, our Chern curvature convention is
\[
 R^E_{i\bar j a\bar b}=-\partial_i\partial_{\bar j}G_{a\bar b}
\]
in a Chern normal holomorphic frame. In particular, for a line metric $G$ its covariant curvature is $-G\,\partial\bar\partial\log G$. For a K\"ahler metric $q$, the Chern curvature has the usual K\"ahler symmetries.

When $q$ is K\"ahler, let $\nabla$ be the Levi--Civita connection of
$g_{\R}$ and set
\begin{equation}\label{eq:real-curvature-convention}
\begin{aligned}
 \mathcal R(A,B)C
 &=\nabla_A\nabla_BC-\nabla_B\nabla_AC-\nabla_{[A,B]}C,\\
 R^{\R}(A,B,C,D)&=g_{\R}\bigl(\mathcal R(A,B)C,D\bigr).
\end{aligned}
\end{equation}
Thus $R^{\R}(X,Y,Y,X)$ is the sectional curvature of the plane
spanned by real orthonormal vectors $X,Y$.
We extend real tensors complex multilinearly when using complex
arguments. The K\"ahler condition identifies the Chern and
Levi--Civita connections, and hence
$R^q(Z,\bar Z,W,\bar W)=R^{\R}(Z,\bar Z,W,\bar W)$ for
$Z,W\in T^{1,0}M$.

For real vectors $X,Y$, our normalization gives
$|X|_{g_{\R}}^2=2|X^{1,0}|_q^2$ and
\begin{equation}\label{eq:real-complex-curvature}
\begin{aligned}
 &4R^q\bigl(X^{1,0},\overline{X^{1,0}},
            Y^{1,0},\overline{Y^{1,0}}\bigr)\\
 &\qquad=R^{\R}(X,JX,JY,Y)\\
 &\qquad=R^{\R}(X,Y,Y,X)+R^{\R}(X,JY,JY,X).
\end{aligned}
\end{equation}
The first equality follows by complex multilinear expansion, and
the second by the K\"ahler symmetries and the first Bianchi identity.
Similarly, for every real $C^2$ function $u$,
\begin{equation}\label{eq:real-complex-hessian}
 \Levi u(X^{1,0})
 =\frac14\bigl(\operatorname{Hess}_{g_{\R}}u(X,X)
       +\operatorname{Hess}_{g_{\R}}u(JX,JX)\bigr).
\end{equation}
Indeed, $\Levi u(Z)=(\nabla^2u)(Z,\bar Z)$ in the K\"ahler case. Expanding $Z=X^{1,0}$ proves the formula.
These standard identities are recorded, with the corresponding
normalizations, in Ni--Zheng \cite[Section~1]{NZ18} and
Ballmann \cite[Exercises~4.54 and~7.50(2)]{Ballmann06}.

The norm-preserving correspondence
$\widehat X=(X-\sqrt{-1}JX)/\sqrt2=\sqrt2X^{1,0}$, used for example by
Chu--Lee--Zhu \cite[Section~2]{CLZ25}, is compatible with the same
metrics. Replacing $X^{1,0},Y^{1,0}$ by $\widehat X,\widehat Y$
changes the coefficient $4$ in \eqref{eq:real-complex-curvature}
to $1$, and the coefficient $1/4$ in \eqref{eq:real-complex-hessian}
to $1/2$. In particular, for $X\ne0$,
\begin{equation}\label{eq:real-holomorphic-sectional}
 H_q(X^{1,0})
 =\frac{R^{\R}(X,JX,JX,X)}{|X|_{g_{\R}}^4}.
\end{equation}

We use the usual holomorphic bisectional curvature
\begin{equation}\label{eq:full-B}
 \Bfull_q(Z,W)=
 \frac{R^q(Z,\bar Z,W,\bar W)}{|Z|_q^2|W|_q^2},\qquad Z,W\ne0.
\end{equation}
No orthogonality is required of $Z,W$. Tam--Yu
\cite[Definition~2.1]{TY12} use instead the denominator
\begin{equation}\label{eq:TY-denominator}
 |Z|_q^2|W|_q^2+|\langle Z,W\rangle_q|^2.
\end{equation}
The ratio of this denominator to $|Z|_q^2|W|_q^2$ lies in $[1,2]$.
A lower bound in either normalization gives one in the other,
up to a change of constant. We use this comparison
when applying their distance Hessian estimate in Section~\ref{sec:bundle}.

\begin{lemma}[Polarization]\label{lem:all-pairs}\label{lem:orthogonal}
Let $R$ be a K\"ahler curvature tensor on a Hermitian vector space with
$a\le H\le b$. For unit vectors $Z,W$, put
$s=|\langle Z,W\rangle|^2$. Then
\begin{equation}\label{eq:all-pair-bound}
 a\left(1+\frac s2\right)-\frac b2
 \le R(Z,\bar Z,W,\bar W)
 \le b\left(1+\frac s2\right)-\frac a2.
\end{equation}
Consequently,
\begin{equation}\label{eq:uniform-full-bound}
 \Bfull\ge\min\{a,3a/2\}-b/2.
\end{equation}
For orthonormal $Z,W$ this reads
$a-b/2\le R(Z,\bar Z,W,\bar W)\le b-a/2$.
\end{lemma}
\begin{proof}
Let $Q(V)=R(V,\bar V,V,\bar V)$, including $Q(0)=0$, and
$\mathcal U=\{1,-1,\sqrt{-1},-\sqrt{-1}\}$. The K\"ahler symmetries give
\begin{equation}\label{eq:full-polarization}
 16R(Z,\bar Z,W,\bar W)
 =\sum_{\zeta\in\mathcal U}Q(Z+\zeta W)-4Q(Z)-4Q(W).
\end{equation}
For unit $Z,W$, direct expansion gives
$\sum_{\zeta\in\mathcal U}|Z+\zeta W|^4=16+8s$.
The inequalities $a|V|^4\le Q(V)\le b|V|^4$, valid also for $V=0$,
therefore imply
\[
 a(16+8s)-8b\le16R(Z,\bar Z,W,\bar W)
 \le b(16+8s)-8a.
\]
This proves \eqref{eq:all-pair-bound}. Minimization over $s\in[0,1]$
gives \eqref{eq:uniform-full-bound}.
\end{proof}

In particular, the pointwise implications
\begin{equation}\label{eq:polarization-signs}
\begin{aligned}
 0<a\le H\le b&\ \Longrightarrow\ \Bfull\ge a-b/2,\\
 -K_1\le H\le-K_0<0&\ \Longrightarrow\
 \Bfull\ge-3K_1/2+K_0/2
\end{aligned}
\end{equation}
supply the bisectional lower bounds required for the distance Hessian
estimates in Lemmas~\ref{lem:cutoff} and~\ref{lem:radial-hessian}.
The bounds $a,b,K_1,K_0$ may depend on the point.

\begin{remark}[Curvature bounds without orthogonality]\label{rem:polarization-comparison}
Ni--Zheng \cite[proof of Corollary~2.1]{NZ18} state the general
identity \eqref{eq:full-polarization} and use orthogonal vectors in
the proof of that corollary. For orthogonal unit vectors $Z,W$, it reads
\[
 4R(Z,\bar Z,W,\bar W)
 =\sum_{\zeta\in\{1,-1,\sqrt{-1},-\sqrt{-1}\}}
 H\!\left(\frac{Z+\zeta W}{\sqrt2}\right)-H(Z)-H(W).
\]
Thus $a\le H\le b$ gives $R(Z,\bar Z,W,\bar W)\ge a-b/2$.
For repeated unit vectors, $H\ge a\ge2a-b$. These two estimates
give the lower bound $a-b/2$ in Li--Wang's convention
\cite[Definition~0.5]{LW05}, recalled in \eqref{eq:LW-definition}.
Remark~\ref{rem:LW-Ni} explains its use in Ni's Schwarz estimate.
By retaining $|\langle Z,W\rangle|^2$, Lemma~\ref{lem:all-pairs}
estimates arbitrary pairs of unit vectors and gives a lower bound
for the usual holomorphic bisectional curvature.
\end{remark}

\subsection{Smooth upper supports for the largest eigenvalue}
The largest eigenvalue may fail to be differentiable where it has
multiplicity greater than one. We formulate its differential inequalities
using $C^2$ upper supports.

Let $f\colon M\to N$ be holomorphic, let $(E_1,G)$ and $(E_2,H)$ be
Hermitian holomorphic bundles over $M$ and $N$, and regard the holomorphic
bundle map $\varphi$ as a map $E_1\to f^*E_2$.
Put $r=\operatorname{rank}E_1$, $B=\varphi^*H$, and write
\[
 \lambda_1\ge\cdots\ge\lambda_r\ge0,
 \qquad \Lambda=\lambda_1,
\]
for the eigenvalues of $B$ with respect to $G$.
At a fixed point $x_0$, choose a local holomorphic frame $e_1,\ldots,e_r$
which is Chern normal for $G$ and diagonalizes $B$ at $x_0$.  Thus
\begin{equation}\label{eq:upper-normal-frame}
 G_{a\bar b}(x_0)=\delta_{ab},\qquad
 dG_{a\bar b}(x_0)=0,\qquad
 B_{a\bar b}(x_0)=\lambda_a\delta_{ab}.
\end{equation}
We use normal holomorphic bundle frames, not normal coordinates
for a Hermitian base metric.

\begin{lemma}\label{lem:upper-support-jets}
Suppose that the largest eigenvalue has multiplicity $\mu$ at $x_0$.
Let $F$ be a real $C^2$ function near $x_0$ such that
\[
 F\ge\Lambda,\qquad F(x_0)=\Lambda(x_0).
\]
In the frame \eqref{eq:upper-normal-frame}, at $x_0$ one has
\begin{equation}\label{eq:upper-first-jet}
 \partial_iB_{k\bar l}=\delta_{kl}\partial_iF,
 \qquad 1\le k,l\le\mu,
\end{equation}
and, as an inequality of Hermitian forms,
\begin{equation}\label{eq:upper-second-jet}
\begin{split}
 F_{i\bar j}\ \ge\ &B_{1\bar1,i\bar j}
                  -\Lambda G_{1\bar1,i\bar j}\\
 &+\sum_{q>\mu}
 \frac{B_{q\bar1,i}B_{1\bar q,\bar j}
       +B_{1\bar q,i}B_{q\bar1,\bar j}}
      {\Lambda-\lambda_q}.
\end{split}
\end{equation}
All quantities on the right are evaluated at $x_0$.  The sum is empty
when $\mu=r$.
\end{lemma}

\begin{proof}
Set $A=B-FG$.  The upper-support property means that $A$ is negative
semidefinite near $x_0$, while its kernel at $x_0$ is
$\operatorname{span}\{e_1,\ldots,e_\mu\}$.  For a smooth section $V$
whose value lies in this kernel, the function
\[
 \psi=A(V,V)=B(V,V)-F G(V,V)
\]
has a local maximum equal to zero at $x_0$.
Taking $V$ with constant coefficients and arbitrary value in $\ker A(x_0)$ gives
\[
 0=\partial_i\psi
   =\sum_{k,l\le\mu}
      (B_{k\bar l,i}-F_i\delta_{kl})V^k\overline{V^l}.
\]
Polarization proves \eqref{eq:upper-first-jet}.

For the second derivative, put $d_q=\Lambda(x_0)-\lambda_q(x_0)>0$
for $q>\mu$. Since $A_{q\bar q}(x_0)=-d_q$, completing squares
in the terms containing the first derivatives of $V$ leads to the
following choice. In local coordinates centered at $x_0$, take
$V^1\equiv1$, $V^k\equiv0$ for $2\le k\le\mu$, and
\begin{equation}\label{eq:upper-prescribed-section}
 V^q(z)=\frac1{d_q}\sum_i
 \bigl(B_{1\bar q,i}(x_0)z^i
       +B_{1\bar q,\bar i}(x_0)\bar z^i\bigr),
 \qquad q>\mu.
\end{equation}
This construction gives a smooth section, which need not be holomorphic.
It satisfies $V(x_0)=e_1$, and its first derivatives vanish for
$q\le\mu$.
Since $A_{1\bar l}=A_{k\bar1}=0$ at $x_0$, all terms involving
second derivatives of $V$ disappear.  Moreover,
$A_{q\bar q}=-d_q$ for $q>\mu$, and normality of $G$ gives
$A_{1\bar q,i}=B_{1\bar q,i}$ and
$A_{q\bar1,i}=B_{q\bar1,i}$.  Differentiating $\psi$ and inserting the
prescribed first derivatives therefore yields
\[
\begin{split}
 \psi_{i\bar j}={}&B_{1\bar1,i\bar j}
       -\Lambda G_{1\bar1,i\bar j}-F_{i\bar j}\\
 &+\sum_{q>\mu}
 \frac{B_{q\bar1,i}B_{1\bar q,\bar j}
       +B_{1\bar q,i}B_{q\bar1,\bar j}}{d_q}.
\end{split}
\]
The two terms in the sum come from the $(1,0)$ and $(0,1)$
derivatives of $V$. Since $\psi$ has a local maximum at $x_0$,
$(\psi_{i\bar j})\le0$, proving \eqref{eq:upper-second-jet}.
\end{proof}

\begin{remark}[Origin of the support calculation]
The argument adapts the Hermitian eigenvalue calculation of
Tosatti--Weinkove \cite[Lemma~3.2]{TW21} and the supporting-function
method of Brendle--Choi--Daskalopoulos \cite[Lemma~5]{BCD17}
to bundle metrics.
Other treatments make the largest eigenvalue simple by perturbing
the endomorphism \cite{Sz18,STW17,CTW19}.
Another approach extends a unit eigenvector at the maximum point to a
local smooth vector field and uses the resulting smooth test function
\cite{TW17,TW19}.
\end{remark}

\subsection{Local Bochner inequalities and metric comparison}
Let $D'$ denote the $(1,0)$ part of the connection induced on
$\operatorname{Hom}(E_1,f^*E_2)$ by the Chern connections.

\begin{proposition}
\label{prop:upper-support-bochner}
In the setting of Lemma~\ref{lem:upper-support-jets}, assume also
that $\Lambda(x_0)>0$.  Set
\[
 s_1=\frac{\varphi(e_1)}{\sqrt\Lambda}\in(E_2)_{f(x_0)},
 \qquad |s_1|_H=1.
\]
For every $v\in T^{1,0}_{x_0}M$, put $u=df(v)$. At $x_0$,
\begin{align}
 \partial\bar\partial F(v,\bar v)
 &\ge \Lambda\Bigl(
 R^{E_1}(v,\bar v,e_1,\bar e_1)
 -R^{E_2}(u,\bar u,s_1,\bar s_1)\Bigr),
 \label{eq:upper-bochner-F}\\
 \partial\bar\partial\log F(v,\bar v)
 &\ge R^{E_1}(v,\bar v,e_1,\bar e_1)
 -R^{E_2}(u,\bar u,s_1,\bar s_1).
 \label{eq:upper-bochner-log}
\end{align}
\end{proposition}

\begin{proof}
Choose also a Chern normal holomorphic frame of $E_2$ at $f(x_0)$,
with first vector $s_1$.  Holomorphicity of $\varphi$ and normality of
the frames give, for $U_v=(D'_v\varphi)e_1$,
\begin{align*}
 B_{1\bar1,i\bar j}v^i\bar v^j
   &=|U_v|_H^2
     -R^{E_2}(df(v),\overline{df(v)},\varphi(e_1),
                                    \overline{\varphi(e_1)}),\\
 -G_{1\bar1,i\bar j}v^i\bar v^j
   &=R^{E_1}(v,\bar v,e_1,\bar e_1).
\end{align*}
Define the nonnegative sum
\[
 \mathcal S(v)=\sum_{q>\mu}
 \frac{|\partial_vB_{q\bar1}|^2+|\partial_vB_{1\bar q}|^2}
      {\Lambda-\lambda_q}\ge0
\]
and abbreviate the curvature difference in
\eqref{eq:upper-bochner-log} by $\mathcal C(v)$.
Lemma~\ref{lem:upper-support-jets} gives the stronger inequality
\begin{equation}\label{eq:upper-bochner-full}
 \partial\bar\partial F(v,\bar v)
 \ge\Lambda\mathcal C(v)+|U_v|_H^2+\mathcal S(v).
\end{equation}
This proves \eqref{eq:upper-bochner-F}.

The derivative identity \eqref{eq:upper-first-jet} gives
\[
 \partial_vF=\partial_vB_{1\bar1}
 =H(U_v,\varphi(e_1))
 =\sqrt\Lambda\,H(U_v,s_1).
\]
Since $F(x_0)=\Lambda>0$, divide
\eqref{eq:upper-bochner-full} by $F$ and subtract
$|\partial_vF|^2/F^2$.  One obtains
\[
 \partial\bar\partial\log F(v,\bar v)
 \ge\mathcal C(v)
 +\frac{|U_v|_H^2-|H(U_v,s_1)|^2}{\Lambda}
 +\frac{\mathcal S(v)}{\Lambda}.
\]
Since $|s_1|_H=1$, Cauchy--Schwarz makes the middle term
nonnegative. Together with $\mathcal S(v)\ge0$, this proves
\eqref{eq:upper-bochner-log}.
\end{proof}

\begin{lemma}\label{lem:two-local}
Let $g,h$ be Hermitian metrics with $Q_g=Q_h$, and write
$\mu=\lambda_{\max}(h^{-1}g)$ and
$\Lambda=\lambda_{\max}(g^{-1}h)$. Fix $x_0\in M$ and let
$F$ be a positive $C^2$ upper support of $\mu$ or $\Lambda$ at
$x_0$. For $e\in T^{1,0}_{x_0}M$ satisfying the indicated norm
conditions, the following inequalities hold at $x_0$:
\begin{align}
 \Levi\log F(e)&\ge(\mu-1)H_g(e)
 &&\text{if }F\text{ supports }\mu,\quad
 |e|_g=1,\ |e|_h^2=\mu^{-1},\label{eq:reverse-bochner}\\
 \Levi\log F(e)&\ge(1-\Lambda^{-1})H_g(e)
 &&\text{if }F\text{ supports }\Lambda,\quad
 |e|_g=1,\ |e|_h^2=\Lambda.\label{eq:forward-bochner}
\end{align}
\end{lemma}
\begin{proof}
For the identity bundle map from $(T^{1,0}M,h)$ to $(T^{1,0}M,g)$,
use the $h$-unit vector $\sqrt\mu\,e$ and the $g$-unit vector $e$.
Applying \eqref{eq:upper-bochner-log} in the direction $e$ gives
\[
 \Levi\log F(e)\ge
 R^h(e,\bar e,\sqrt\mu e,\overline{\sqrt\mu e})-Q_g(e)
 =\mu Q_h(e)-Q_g(e)=(\mu-1)H_g(e).
\]
For the identity from $g$ to $h$, use the unit vectors $e$ and
$e/\sqrt\Lambda$. The same formula gives
\[
 \Levi\log F(e)\ge Q_g(e)-\Lambda^{-1}Q_h(e)
 =(1-\Lambda^{-1})H_g(e).
\]
\end{proof}

Lemma~\ref{lem:two-local} requires neither completeness nor the K\"ahler condition.
The factor $\mu-1$ grows linearly, whereas $1-\Lambda^{-1}$ remains
bounded as $\Lambda\to\infty$. This difference explains the
order of comparison in Section~\ref{sec:critical}: the estimate for
$\Lambda$ uses the bound $h\le Lg$ supplied by
Lemma~\ref{lem:automatic-bound}.

\section{Ordinary cutoffs and their geometric limitation}\label{sec:bundle}
We first establish a Schwarz estimate for bundle maps using ordinary
distance cutoffs. We then apply it under $Q_g=Q_h>0$, allowing the
positive curvature lower bounds to vary with the point.

\subsection{Ordinary distance cutoffs and uniform bundle comparison}
\begin{lemma}[Distance cutoffs]\label{lem:cutoff}
Let $(M,q)$ be complete K\"ahler, fix $o\in M$, and suppose that
$\Bfull_q\ge-K$ for a constant $K\ge0$. There is a smooth nonincreasing
function $\eta\colon[0,\infty)\to[0,1]$ satisfying
\[
 \eta=1\text{ on }[0,1/2],\quad
 \eta>0\text{ on }[0,1),\quad
 \eta=0\text{ on }[1,\infty),\quad
 |\eta'|+|\eta''|+\frac{(\eta')^2}{\eta}\le C,
\]
where the quotient is considered only where $\eta>0$.
For $r=d_q(o,\cdot)$ and $\chi_R=\eta(r/R)$, the support of $\chi_R$
is compact, $\chi_R=1$ on $B_q(o,R/2)$, and at its positive smooth points
\begin{equation}\label{eq:log-cutoff-bound}
 \Levi\log\chi_R(v)
 \ge-\frac{\varepsilon_R}{\chi_R}|v|_q^2,
 \qquad
 \varepsilon_R=C\left(R^{-2}+\sqrt K\,R^{-1}\right).
\end{equation}
\end{lemma}
\begin{proof}
Choose $\eta$ to be the square of a standard nonincreasing smooth
cutoff. The Hopf--Rinow theorem \cite[Chapter~6]{Lee18} gives compact
support. The complex Hessian
comparison of Tam--Yu \cite[Theorem~2.1]{TY12}, applied to distance
from a point, gives
\begin{equation}\label{eq:distance-hessian}
 \Levi r(v)\le C\left(r^{-1}+\sqrt K\right)|v|_q^2,
 \qquad |\partial r(v)|^2\le C|v|_q^2
\end{equation}
away from $o$ and its cut locus. Indeed, $\Bfull_q\ge-K$ implies
the bound $-K$ in the normalization \eqref{eq:TY-denominator}. The constants absorb the real/complex metric normalization.

Direct differentiation gives
\begin{equation}\label{eq:log-cutoff}
 \Levi\log\chi_R(v)
 =\left(\frac{\eta''}{R^2\chi_R}
       -\frac{(\eta')^2}{R^2\chi_R^2}\right)|\partial r(v)|^2
  +\frac{\eta'}{R\chi_R}\Levi r(v).
\end{equation}
Since $\eta'\le0$, the Hessian upper bound controls the last term
from below. On the transition region $r\ge R/2$, these estimates
give \eqref{eq:log-cutoff-bound}. The cutoff is constant near $o$.
At a cut-locus maximum, the Calabi trick \cite{Calabi} replaces $r$
by a local smooth upper support and hence $\chi_R$ by a local smooth
lower support, to which the same estimate applies in the limiting
maximum-principle argument.
\end{proof}

\begin{remark}\label{rem:LW-Ni}
Li--Wang's convention \cite[Definition~0.5]{LW05} is
\begin{equation}\label{eq:LW-definition}
 \BK(q)\ge k\quad\Longleftrightarrow\quad
 R^q_{\alpha\bar\alpha\beta\bar\beta}
 \ge k(1+\delta_{\alpha\beta})
 \quad\text{in every }q\text{-unitary frame}.
\end{equation}
As explained in Remark~\ref{rem:polarization-comparison}, two-sided holomorphic
sectional curvature bounds give a lower bound in this convention.
Ni uses Li--Wang's comparison argument to control the
ordinary distance cutoff, obtains the local Schwarz estimate
\cite[Section~5, estimate~(5.3)]{Ni21}, and then lets the radius tend
to infinity. Applying the global estimate to the identity map in
both directions gives his metric comparison under constant negative
two-sided holomorphic sectional curvature bounds.
Under our lower bound for the usual bisectional curvature, the
bound \eqref{eq:distance-hessian} can also be obtained by adapting the
differential-inequality argument of Li--Wang \cite[Section~1]{LW05}.
We use Tam--Yu \cite[Theorem~2.1]{TY12} to quote the full complex
Hessian estimate directly, since Lemma~\ref{lem:all-pairs} controls
arbitrary pairs, as in their curvature assumption.
\end{remark}

For a holomorphic bundle map $\varphi:E_1\to f^*E_2$, write
\begin{equation}\label{eq:lambda-intro}
 \Lambda(x)=\max_{\xi\ne0}
 \frac{|\varphi(\xi)|_H^2}{|\xi|_G^2}.
\end{equation}
\begin{theorem}[Bundle comparison]\label{thm:main-bundle}
Let $(M,q)$ be complete K\"ahler with usual bisectional curvature
bounded below. Let $f:M\to N$ be holomorphic, let $(E_1,G)$ and
$(E_2,H)$ be Hermitian holomorphic bundles over $M$ and $N$, and let
$\varphi:E_1\to f^*E_2$ be holomorphic. Suppose that constants
$K_0>0$ and $\kappa\ge0$ have the following property: for every
$x\in M$ and every $\xi\in(E_1)_x$ with $\varphi(\xi)\ne0$,
there exists a nonzero $w\in T_x^{1,0}M$ satisfying
\begin{align}
 R^{E_1}(w,\bar w,\xi,\bar\xi)
 &\ge K_0|w|_q^2|\varphi(\xi)|_H^2,\label{eq:intro-cross}\\
 R^{E_2}(df(w),\overline{df(w)},\varphi(\xi),\overline{\varphi(\xi)})
 &\le\kappa R^{E_1}(w,\bar w,\xi,\bar\xi).
 \label{eq:intro-dominance}
\end{align}
Then $\varphi^*H\le\kappa G$.
\end{theorem}
\begin{proof}
Take $\chi_R=\eta(r/R)$ from Lemma~\ref{lem:cutoff} and set
\[
 Q_R=\max_M(\chi_R\Lambda).
\]
The maximum exists because $\chi_R$ has compact support and $\Lambda$
is continuous. If $Q_R=0$, the desired estimate holds on
$B_q(o,R/2)$. Otherwise choose a positive maximum point $x_R$.
If $\Lambda(x_R)\le\kappa$, then $Q_R\le\kappa$. It remains to
consider $\Lambda(x_R)>\kappa$.

Using the Calabi lower support for $\chi_R$ when necessary, and
retaining the same notation, define near $x_R$
\begin{equation}\label{eq:constructed-upper}
 F=\frac{Q_R}{\chi_R}.
\end{equation}
Then $F\ge\Lambda$ and $F(x_R)=\Lambda(x_R)$, so $F$ is an upper
support of the type used in Lemma~\ref{lem:upper-support-jets}.
Moreover, $F\chi_R\equiv Q_R$ locally, hence
\begin{equation}\label{eq:constant-log}
 \Levi\log F(v)+\Levi\log\chi_R(v)=0.
\end{equation}

At $x_R$, choose $e_1\in(E_1)_{x_R}$ with
$|e_1|_G=1$ and $|\varphi(e_1)|_H^2=\Lambda(x_R)$.
Choose $w$ satisfying \eqref{eq:intro-cross}--\eqref{eq:intro-dominance} and normalize it by $|w|_q=1$. Complete $e_1$ to the normal frame in
Lemma~\ref{lem:upper-support-jets}, and put
\[
 \Lambda=\Lambda(x_R),\qquad
 s_1=\frac{\varphi(e_1)}{\sqrt\Lambda},\qquad
 A=R^{E_1}(w,\bar w,e_1,\bar e_1).
\]
The assumptions give $A\ge K_0\Lambda>0$ and
\[
 R^{E_2}(df(w),\overline{df(w)},s_1,\bar s_1)
 \le\frac\kappa\Lambda A.
\]
The local inequality \eqref{eq:upper-bochner-log}, together with
\eqref{eq:constant-log} and \eqref{eq:log-cutoff-bound}, therefore gives
\begin{equation}\label{eq:bundle-max-ineq}
 0\ge\left(1-\frac\kappa\Lambda\right)A
       -\frac{\varepsilon_R}{\chi_R(x_R)}.
\end{equation}
Multiplying by $\chi_R(x_R)\Lambda/A$ yields
\[
 \chi_R(x_R)(\Lambda-\kappa)
 \le\varepsilon_R\frac\Lambda A
 \le\frac{\varepsilon_R}{K_0}.
\]
Since $0\le\chi_R\le1$ and $\kappa\ge0$, both cases give
\begin{equation}\label{eq:bundle-local}
 Q_R\le\kappa+\frac{\varepsilon_R}{K_0},\qquad
 \sup_{B_q(o,R/2)}\Lambda
 \le\kappa+\frac{C}{K_0}
       \left(R^{-2}+\sqrt K\,R^{-1}\right).
\end{equation}
Every fixed point eventually lies in $B_q(o,R/2)$.
Letting $R\to\infty$ gives $\varphi^*H\le\kappa G$.
\end{proof}

\begin{example}\label{ex:sharp}
On $M=N=\C$ with the Euclidean K\"ahler metric $q$, take $f=\Id$
and the trivial line bundles with metrics
\[
 G(z)=e^{-|z|^2},\qquad H(z)=\kappa e^{-|z|^2},\qquad
 \varphi=\Id,\quad \kappa>0.
\]
With $|\partial_z|_q=1$, their covariant curvatures satisfy
\[
 R^{E_1}(w,\bar w,\xi,\bar\xi)=|w|_q^2|\xi|_G^2,
 \qquad R^{E_2}=\kappa R^{E_1}.
\]
The assumptions hold with $K_0=1/\kappa$, and
$\varphi^*H=\kappa G$. Thus the constant is sharp even on a
noncompact base: the positive bundle-curvature coefficient imposes no
positive sectional lower bound on the auxiliary metric $q$.
\end{example}

\subsection{Tangent bundles and metric rigidity}
Taking $\varphi=df$ in Theorem~\ref{thm:main-bundle} gives a comparison
of tangent maps.

\begin{corollary}\label{cor:tangent}
Let $(M,q)$ be complete K\"ahler with usual bisectional curvature
bounded below, let $g$ be a Hermitian metric on $M$, and let
$f:M\to(N,h)$ be a holomorphic map to a Hermitian manifold.
Suppose that constants $K_0>0$ and $\kappa\ge0$ satisfy the following
condition: for every $x\in M$ and every $\xi\in T_x^{1,0}M$ with
$df(\xi)\ne0$, there exists $w\ne0$ such that
\begin{align}
 R^g(w,\bar w,\xi,\bar\xi)
 &\ge K_0|w|_q^2|df(\xi)|_h^2,\label{eq:tangent-source}\\
 R^h(df(w),\overline{df(w)},df(\xi),\overline{df(\xi)})
 &\le\kappa R^g(w,\bar w,\xi,\bar\xi).
 \label{eq:tangent-target}
\end{align}
Then $f^*h\le\kappa g$.
\end{corollary}
\begin{proof}
Apply Theorem~\ref{thm:main-bundle} with $E_1=T^{1,0}M$,
$E_2=T^{1,0}N$, $G=g$, $H=h$, and $\varphi=df$.
\end{proof}

The auxiliary metric $q$ need not equal $g$. In particular, $g$ itself
need not be complete or K\"ahler. Taking $w=\xi$ expresses the
curvature conditions in terms of $Q_g$ and $Q_h$.

\begin{corollary}[Comparison of curvature quartics]\label{cor:quartic}
Under the geometric and mapping assumptions of
Corollary~\ref{cor:tangent}, suppose that constants $K_0>0$ and
$\kappa\ge0$ satisfy
\begin{equation}\label{eq:quartic-assumption}
 Q_g(\xi)\ge K_0|\xi|_q^2|df(\xi)|_h^2,
 \qquad Q_h(df(\xi))\le\kappa Q_g(\xi)
\end{equation}
for every $x\in M$ and every $\xi\in T_x^{1,0}M$ with
$df(\xi)\ne0$. Then $f^*h\le\kappa g$.
\end{corollary}
\begin{proof}
Take $w=\xi$ in Corollary~\ref{cor:tangent}.
\end{proof}

For identity maps, equality of the quartics supplies the target
curvature comparison in both directions.
\label{subsec:uniform-positive}

\begin{corollary}
\label{prop:uniform-positive-direct}
Let $g$ be a complete K\"ahler metric and $h$ a Hermitian metric on
$M$. Suppose that $Q_g=Q_h$ and, for constants $0<a_g\le b_g<\infty$
and $a_h>0$,
\begin{equation}\label{eq:direct-positive-assumptions}
 a_g\le H_g(x,v)\le b_g,\qquad H_h(x,v)\ge a_h
 \quad(x\in M,\ v\ne0).
\end{equation}
Then $g=h$.
\end{corollary}
\begin{proof}
The sectional bounds and $Q_g=Q_h$ give
\[
 a_h|v|_h^4\le Q_h(v)=Q_g(v)\le b_g|v|_g^4,
\]
so $h\le Lg$, where $L=\sqrt{b_g/a_h}$. Polarization
(Lemma~\ref{lem:all-pairs}) gives a uniform bisectional curvature
lower bound for $g$. Apply Theorem~\ref{thm:main-bundle} with
$q=g$, $f=\Id$, $\varphi=\Id$, $w=\xi$, and $\kappa=1$.
For the bundle map $(T^{1,0}M,g)\to(T^{1,0}M,h)$,
\[
 Q_g(\xi)\ge a_g|\xi|_g^4
 \ge\frac{a_g}{L}|\xi|_g^2|\xi|_h^2,
\]
and the theorem gives $h\le g$. For the reverse bundle map,
\[
 Q_h(\xi)=Q_g(\xi)\ge a_g|\xi|_g^4,
\]
so the theorem gives $g\le h$. Both target curvature inequalities
are equalities because $Q_g=Q_h$. The two applications use the same
background $q=g$, so no corresponding completeness or distance
Hessian assumptions are needed for $h$.
\end{proof}

Although this proof does not use compactness, its curvature assumptions
already imply it. By Tsukamoto's theorem \cite[Theorem~1]{Tsukamoto},
a complete K\"ahler manifold with a uniform positive holomorphic
sectional lower bound is compact.

\begin{corollary}
\label{cor:positive-pinched}
If $g$ is a complete K\"ahler metric with $H_g\ge a>0$ and $h$ is
a Hermitian metric with $Q_h=Q_g$, then $g=h$.
\end{corollary}
\begin{proof}
Tsukamoto's theorem gives compactness. Thus $H_g$ is bounded above,
while $H_h>0$ has a positive minimum on the $h$-unit tangent sphere
bundle. Corollary~\ref{prop:uniform-positive-direct} applies.
\end{proof}

\begin{remark}\label{rem:uniform-positive-scope}
Xiong--Yang--Yau \cite[Corollary~1.4]{XYY} prove rigidity from
$Q_g=Q_h>0$ for Hermitian metrics on a compact complex manifold.
In Corollary~\ref{cor:positive-pinched}, compactness instead follows
from completeness and the uniform positive lower bound for $H_g$,
by Tsukamoto's theorem.
\end{remark}

\subsection{Variable lower bounds and the compactness obstruction}
\label{sec:scope}
The uniform positive sectional lower bound has therefore excluded
noncompact applications. We next replace the constant $K_0$ in the
bundle estimate by a positive function and compare its decay with the
ordinary cutoff error.

\begin{proposition}
\label{prop:ordinary-variable}
Assume the geometric and bundle setting of
Theorem~\ref{thm:main-bundle}, with $M$ noncompact and
$\Bfull_q\ge-K$. Replace $K_0$ in \eqref{eq:intro-cross} by a
positive continuous function $a(x)$, keeping the same constant
$\kappa$ in \eqref{eq:intro-dominance}. Set
\[
 a_R=\inf_{R/2\le r_q\le R}a(x).
\]
Then
\begin{equation}\label{eq:ordinary-variable}
 \sup_{B_q(o,R/2)}\Lambda
 \le\kappa+\frac{C}{a_R}
       \left(R^{-2}+\sqrt K\,R^{-1}\right).
\end{equation}
If the error tends to zero along a sequence $R_j\to\infty$, then
$\varphi^*H\le\kappa G$.
\end{proposition}
\begin{proof}
Use $Q_R=\max\chi_R\Lambda$ as in the proof of
Theorem~\ref{thm:main-bundle}. If $Q_R\le\kappa$, there is nothing
to prove. Otherwise its maximum point has $\Lambda>\kappa$ and
cannot lie in the open ball where $\chi_R\equiv1$: the constant
upper support there would satisfy
$0=\Levi\log F(w)\ge(1-\kappa/\Lambda)A>0$.
Thus $R/2\le r_q(x_R)<R$. In \eqref{eq:bundle-max-ineq},
\[
 A\ge a(x_R)\Lambda\ge a_R\Lambda,
\]
and the same multiplication gives $Q_R\le\kappa+\varepsilon_R/a_R$.
This proves \eqref{eq:ordinary-variable}. The annulus is compact, so
$a_R>0$. If $\varepsilon_{R_j}/a_{R_j}\to0$, every fixed point
eventually lies in $B_q(o,R_j/2)$, and letting $j\to\infty$ gives
$\varphi^*H\le\kappa G$.
\end{proof}

The error bound in \eqref{eq:ordinary-variable} is
$\varepsilon_R/a_R$, with $\varepsilon_R$ as in
\eqref{eq:log-cutoff-bound}. For fixed $K>0$, $\varepsilon_R$ has
order $R^{-1}$, and $a(x)r_q(x)^p\to\infty$ makes this quotient tend
to zero when $0<p\le1$. When $K=0$, $\varepsilon_R$ has order
$R^{-2}$ and the corresponding range is $0<p\le2$.
For larger $p$, the growth condition alone does not ensure that the
quotient tends to zero.

To apply this estimate under $Q_g=Q_h>0$, let $g$ be complete
K\"ahler, let $h$ be Hermitian, and assume $Q_g=Q_h$ and
$\Bfull_g\ge-K$. Suppose that positive continuous functions $a_g,a_h$
satisfy $H_g\ge a_g$ and $H_h\ge a_h$. If an upper bound
$H_g\le b_g$ is prescribed instead of the bisectional bound,
Lemma~\ref{lem:all-pairs} gives $\Bfull_g\ge a_g-b_g/2$, so
$a_g-b_g/2\ge-K$ suffices. With $q=g$ and $w=\xi$, the two bundle
maps use the inequalities
\begin{equation}\label{eq:ordinary-tangent-coefficients}
 \begin{aligned}
 Q_g(\xi)&\ge c(x)|\xi|_g^2|\xi|_h^2,
 &c(x)&=\sqrt{a_g(x)a_h(x)},\\
 \qquad Q_h(\xi)=Q_g(\xi)&\ge a_g(x)|\xi|_g^4.
 \end{aligned}
\end{equation}
The first follows by multiplying the two sectional lower bounds and
taking the square root. Thus the forward and reverse mixed coefficients
are $c$ and $a_g$, respectively.

For the reverse bundle map, the coefficient $a_g$ is already a
lower bound for $H_g$. Set $a_{g,R}=\inf_{R/2\le r_g\le R}a_g$.
Making the corresponding error bound tend to zero along $R_j\to\infty$
gives
\begin{equation}\label{eq:ordinary-common-bound}
 \frac{\varepsilon_{R_j}}{a_{g,R_j}}\longrightarrow0
 \quad\Longrightarrow\quad R_j^2a_{g,R_j}\longrightarrow\infty,
\end{equation}
because $\varepsilon_R\ge CR^{-2}$. Changing the allocation of decay
exponents between $a_g$ and $a_h$ does not avoid this condition on
$a_g$. The following index-form argument excludes it on a complete
noncompact background.

\begin{proposition}[Compactness from a slowly decaying lower bound]
\label{prop:compactness-threshold}
Let $(M,g)$ be a connected complete K\"ahler manifold, fix $o\in M$,
and put $r=d_g(o,\cdot)$. Suppose that a positive function $a$ satisfies
$H_g(x,v)\ge a(x)$ for every $x\in M$ and $v\ne0$.
Assume that, for every $A>0$, there is $R_A>0$ such that
\[
 r(x)^2a(x)\ge A\qquad\text{whenever }r(x)\ge R_A.
\]
Then $M$ is compact.
\end{proposition}
\begin{proof}
Assume, to the contrary, that $M$ is noncompact. Completeness then
provides a unit-speed minimizing geodesic ray
$\gamma:[0,\infty)\to M$ from $o$. Since $\nabla J=0$,
$J\dot\gamma$ is parallel and perpendicular to $\dot\gamma$.
By \eqref{eq:real-holomorphic-sectional},
$R^{\R}(\dot\gamma,J\dot\gamma,J\dot\gamma,\dot\gamma)
=H_g(\dot\gamma^{1,0})\ge a(\gamma(t))$.
We apply the second variation formula \cite[Chapter~10]{Lee18}
in this holomorphic plane.

Fix $A>4\pi^2$ and take $R\ge2R_A$.
On $\{R/2\le r\le R\}$, the assumed lower bound gives
$a_R:=\inf_{R/2\le r\le R}a\ge A/R^2$.
On $[R/2,R]$, take
\[
 V(t)=\sin\!\left(\frac{2\pi(t-R/2)}R\right)J\dot\gamma(t).
\]
Its endpoints vanish. Since this segment of $\gamma$ is minimizing
and $r(\gamma(t))=t$, the second variation gives
\begin{align*}
 0&\le\int_{R/2}^R
 \left\{\frac{4\pi^2}{R^2}
 \cos^2\!\left(\frac{2\pi(t-R/2)}R\right)
 -a_R\sin^2\!\left(\frac{2\pi(t-R/2)}R\right)\right\}\,dt\\
 &=\frac{\pi^2}{R}-\frac{Ra_R}{4}.
\end{align*}
Since $a_R\ge A/R^2$, the last expression is at most
$(\pi^2-A/4)/R<0$, a contradiction.
The same index inequality bounds $R^2a_R$ on every annulus.
With $a=a_g$, it therefore also excludes the subsequence condition
\eqref{eq:ordinary-common-bound}.
\end{proof}

\begin{remark}
The use of the holomorphic plane along a minimizing geodesic follows
Tsukamoto's compactness argument \cite{Tsukamoto}. Here the index
form is tested on segments $[R/2,R]$, so the curvature lower bound
need not be uniform. For a uniform mixed-curvature lower bound, see
Chu--Lee--Tam \cite[Proposition~7.2]{CLT22}.
\end{remark}

Thus a complete noncompact K\"ahler manifold admits no positive lower
bound $a$ for $H_g$ in all directions with $r_g^2a\to\infty$.
The index-form argument also excludes \eqref{eq:ordinary-common-bound},
so the vanishing-error condition above leads back to compactness,
as does the uniform bound in Corollary~\ref{prop:uniform-positive-direct}.
For $a_g$ of order $(1+r_g)^{-2}$, the term $R^{-2}/a_{g,R}$ in
\eqref{eq:ordinary-variable} does not tend to zero.
Section~\ref{sec:critical} obtains rigidity at this scale using a more
precise distance Hessian estimate and a logarithmic distance cutoff.

\section{Logarithmic distance cutoffs and metric rigidity}
\label{sec:critical}

A cutoff of $\log(1+r^2)$ makes the error small relative to the
curvature lower bound $(1+r)^{-2}$. Together with a length comparison,
this proves Theorem~\ref{thm:hsc-critical}.

\subsection{A complex Hessian estimate for the distance}

\begin{lemma}[Distance Hessian estimate]
\label{lem:radial-hessian}
Let $(M,q)$ be complete K\"ahler, fix $o\in M$, and put
$r=d_q(o,\cdot)$. Suppose that, for some $A\ge0$,
\begin{equation}\label{eq:radial-B}
 \Bfull_q(Z,W)\ge-\frac{A}{(1+r)^2}
 \qquad(Z,W\ne0).
\end{equation}
Away from $o$ and its cut locus,
\begin{equation}\label{eq:radial-hessian}
 \Levi r(v)\le\frac{C_A}{r}|v|_q^2.
\end{equation}
At every $x$ with $r(x)>0$, there is a local smooth upper support
$\widetilde r\ge r$, with $\widetilde r(x)=r(x)$, such that
\[
 (\Levi\widetilde r)_x(v)\le\frac{C_A}{r(x)}|v|_{q,x}^2,
 \qquad
 |\partial\widetilde r_x(v)|^2\le C|v|_{q,x}^2.
\]
The constants are independent of $x$.
\end{lemma}

\begin{proof}
First suppose that $r$ is smooth at $x$, and set $s=r(x)$.
Let $\gamma:[0,s]\to M$ be the unit-speed minimizing geodesic
from $o$ to $x$, with $T=\dot\gamma$. Parallel transport a real
vector $X\in T_xM$ along $\gamma$ to a field $E$.
The K\"ahler condition makes $JE$ parallel as well.
All real norms and Hessians in this proof are taken with respect
to $g_{\R}$. For the trial fields $V(t)=tE(t)/s$ and
$JV(t)=tJE(t)/s$, the index lemma \cite[Chapter~10]{Lee18} gives
\[
 \operatorname{Hess}r(X,X)+\operatorname{Hess}r(JX,JX)
 \le I(V,V)+I(JV,JV),
\]
where
\[
 I(V,V)=\int_0^s
 \bigl(|D_tV|^2-R^{\R}(T,V,V,T)\bigr)\,dt
\]
is the index form, with the real curvature convention
\eqref{eq:real-curvature-convention}.
The radial components have zero distance Hessian and contribute
nonnegative terms to the trial index forms, so this inequality
also holds when $X$ or $JX$ has a radial component.

The sum of the curvature terms is precisely the quantity
controlled by \eqref{eq:radial-B}. Indeed,
\eqref{eq:real-complex-curvature} gives
\[
\begin{aligned}
 &R^{\R}(T,E,E,T)+R^{\R}(T,JE,JE,T)\\
 &\qquad=4R^q\bigl(T^{1,0},\overline{T^{1,0}},
                    E^{1,0},\overline{E^{1,0}}\bigr)\\
 &\qquad\ge-\frac{4A}{(1+t)^2}
              |T^{1,0}|_q^2|E^{1,0}|_q^2
 =-\frac{A|X|^2}{(1+t)^2},
\end{aligned}
\]
because $r(\gamma(t))=t$, $|T^{1,0}|_q^2=1/2$, and
$|E^{1,0}|_q^2=|X|^2/2$. Consequently,
\[
\begin{aligned}
 I(V,V)+I(JV,JV)
 &\le\frac{2|X|^2}{s}
   +\frac{A|X|^2}{s^2}
      \int_0^s\frac{t^2}{(1+t)^2}\,dt\\
 &\le\frac{(2+A)|X|^2}{s}.
\end{aligned}
\]
For any $v\in T_x^{1,0}M$, take $X=v+\bar v$, so that
$X^{1,0}=v$ and $|X|^2=2|v|_q^2$.
The index inequality and \eqref{eq:real-complex-hessian} now yield
\[
 \Levi r(v)
 =\frac14\bigl(\operatorname{Hess}r(X,X)
                  +\operatorname{Hess}r(JX,JX)\bigr)
 \le\frac{2+A}{4s}|X|^2
 =\frac{1+A/2}{s}|v|_q^2.
\]
This proves \eqref{eq:radial-hessian} wherever $r$ is smooth.

At a cut point we use the standard Calabi construction
\cite{Calabi}. Because the curvature bound refers to the original
base point, we check that the preceding estimate survives this
change. Along a minimizing geodesic choose
$0<\varepsilon<s/2$ and set
$r_\varepsilon(y)=\varepsilon+d_q(\gamma(\varepsilon),y)$,
a local smooth upper support of $r$ at $x$.
Along the remaining segment the original distance is $\varepsilon+t$,
and
\[
 -\frac{A}{(1+\varepsilon+t)^2}
 \ge-\frac{A}{(1+t)^2},
 \qquad
 \frac1{s-\varepsilon}\le\frac2s.
\]
The first inequality permits the same index-form calculation on that
segment, and the second keeps its constant uniform.
Consequently $\Levi r_\varepsilon\le2C_Aq/s$ at $x$.
The distance gradient also gives
$|\partial r_\varepsilon(v)|^2\le C|v|_q^2$ there.
Increasing $C_A$ proves the support assertion.
\end{proof}

\subsection{The logarithmic distance cutoff}

Lemma~\ref{lem:radial-hessian} gives local upper supports of
$\Psi=\log(1+r^2)$ whose complex Hessian and squared gradient are
bounded above by a multiple of $(1+r)^{-2}$.
Dividing $\Psi$ by $\log(1+R^2)$ preserves this decay and introduces
a factor tending to zero.

The use of exhaustion functions in Schwarz estimates appears in
Royden's work \cite[pp.~555--557]{Roy80}. Ni explains how an
exhaustion condition on the gradient and complex Hessian can replace
the domain bisectional curvature lower bound
\cite[discussion after Theorem~1.4]{Ni21}. Yu uses $\log(1+r^2)$
as an exhaustion in the almost Hermitian setting
\cite[proof of Theorem~3.3]{Yu22}.

\begin{lemma}[Logarithmic distance cutoff]
\label{lem:log-distance-cutoff}
In the setting of Lemma~\ref{lem:radial-hessian}, let
$\eta$ be the cutoff from Lemma~\ref{lem:cutoff}, and set
\[
 \Psi=\log(1+r^2),\qquad
 T_R=\log(1+R^2),\qquad
 \chi_R=\eta(\Psi/T_R),\qquad T_R\ge1.
\]
Then $\chi_R$ has compact support in $\overline{B_q(o,R)}$
and equals one on $\{\Psi\le T_R/2\}$.
For every $x_R$ with $\chi_R(x_R)>0$, there is a positive
$C^2$ function $\widetilde\chi_R$ on a neighborhood $U_R$ of
$x_R$ such that
\[
 \widetilde\chi_R\le\chi_R\ \text{on }U_R,\qquad
 \widetilde\chi_R(x_R)=\chi_R(x_R),
\]
and, for every $v\in T_{x_R}^{1,0}M$,
\begin{equation}\label{eq:logarithmic-error}
 (\Levi\log\widetilde\chi_R)_{x_R}(v)
 \ge-\frac{C}{T_R\chi_R(x_R)(1+r(x_R))^2}
       |v|_{q,x_R}^2.
\end{equation}
Thus $\widetilde\chi_R$ is a lower support of $\chi_R$ at $x_R$.
Also, $\chi_R=1$ on every fixed compact set for all sufficiently
large $R$.
\end{lemma}

\begin{proof}
The support and the region where $\chi_R=1$ follow from the
corresponding properties of $\eta$. Completeness makes the closed
ball $\overline{B_q(o,R)}$ compact. Since $\Psi$ is bounded on
every fixed compact set and $T_R\to\infty$, the cutoff eventually equals
one there. It remains to construct the lower support and
prove \eqref{eq:logarithmic-error}.

Fix $x_R$ with $\chi_R(x_R)>0$. If $r$ is smooth near $x_R$, take
$\widetilde\Psi=\Psi$. At $x_R=o$ use the same choice, since
$r^2$ is smooth near $o$. Otherwise take the upper support
$\widetilde r$ from Lemma~\ref{lem:radial-hessian} and put
$\widetilde\Psi=\log(1+\widetilde r^{\,2})$.
In each case $\widetilde\Psi\ge\Psi$ near $x_R$ and
$\widetilde\Psi(x_R)=\Psi(x_R)$. Define
$\widetilde\chi_R=\eta(\widetilde\Psi/T_R)$.
The monotonicity of $\eta$ gives
$\widetilde\chi_R\le\chi_R$ and
$\widetilde\chi_R(x_R)=\chi_R(x_R)$.
By shrinking the neighborhood, $\widetilde\chi_R$ is positive there.

We next estimate the derivatives of this support at $x_R$.
Write $s=r(x_R)$. If $s>0$, the chain rule gives
\begin{align*}
 (\Levi\widetilde\Psi)_{x_R}(v)
 &=\frac{2s}{1+s^2}(\Levi\widetilde r)_{x_R}(v)
   +\frac{2(1-s^2)}{(1+s^2)^2}
        |\partial\widetilde r_{x_R}(v)|^2,\\
 |\partial\widetilde\Psi_{x_R}(v)|^2
 &=\frac{4s^2}{(1+s^2)^2}
        |\partial\widetilde r_{x_R}(v)|^2,
\end{align*}
where $\widetilde r=r$ in the smooth case.
The coefficient of $\Levi\widetilde r$ is positive.
Applying Lemma~\ref{lem:radial-hessian} and discarding a negative
contribution from $1-s^2$ therefore yields
\[
 (\Levi\widetilde\Psi)_{x_R}(v)
 \le\frac{C}{(1+s)^2}|v|_{q,x_R}^2,\qquad
 |\partial\widetilde\Psi_{x_R}(v)|^2
 \le\frac{C}{(1+s)^2}|v|_{q,x_R}^2.
\]
These estimates also hold at $s=0$ by the smoothness of $r^2$
and continuity.

For the remaining calculation write $\chi=\chi_R(x_R)$,
and evaluate $\eta'$ and $\eta''$ at $\Psi(x_R)/T_R$.
At $x_R$ we have
\begin{align*}
 (\Levi\log\widetilde\chi_R)_{x_R}(v)
 &=\frac{\eta'}{T_R\chi}
       (\Levi\widetilde\Psi)_{x_R}(v)\\
 &\quad+\frac1{T_R^2}
   \left(\frac{\eta''}{\chi}
         -\frac{(\eta')^2}{\chi^2}\right)
       |\partial\widetilde\Psi_{x_R}(v)|^2\\
 &\ge-\frac{C(T_R^{-1}+T_R^{-2})}{\chi(1+s)^2}
             |v|_{q,x_R}^2.
\end{align*}
Here $\eta'\le0$ permits the use of the upper Hessian bound,
and the bounds for $|\eta'|$, $|\eta''|$, and $(\eta')^2/\eta$
from Lemma~\ref{lem:cutoff} control the two terms.
Since $T_R\ge1$, this is \eqref{eq:logarithmic-error}.
\end{proof}

\subsection{Comparison of two metrics}

We first prove $g\le h$ without assuming a bound on the metric ratio.
To prove $h\le g$, the bound $h\le Lg$ controls the remaining factor
in \eqref{eq:forward-bochner}.

\begin{corollary}
\label{thm:critical-positive}
Let $g$ be complete K\"ahler and $h$ Hermitian on $M$, with
$Q_g=Q_h$. Suppose that
\[
 H_g(x,v)\ge\frac{c}{(1+r_g(x))^2},\qquad
 \Bfull_g(x;Z,W)\ge-\frac{A}{(1+r_g(x))^2}
\]
for all nonzero vectors and pairs, where $c>0$ and $A\ge0$.
Then $g\le h$. If also $h\le Lg$ for a constant $L>0$,
then $g=h$.
\end{corollary}

\begin{proof}
First we prove $g\le h$. Put $\sigma=(1+r_g)^{-2}$,
$\mu=\lambda_{\max}(h^{-1}g)$, and
$P_R=\max_M(\chi_R\mu)$, using the cutoff built from $g$.
The function $\mu$ is positive and continuous, while $\chi_R$
is continuous and has compact support. Thus the maximum is attained and is positive because $\chi_R(o)=1$ and $\mu(o)>0$.
Only boundedness on this fixed compact support is needed.

Suppose $P_R>1$, and let $x_R$ be a maximum point.
Then $\chi_R(x_R)>0$ and $\mu(x_R)>1$.
Take the lower support from Lemma~\ref{lem:log-distance-cutoff}
and define $F=P_R/\widetilde\chi_R$ near $x_R$.
The inequalities
$\widetilde\chi_R\le\chi_R$ and $\chi_R\mu\le P_R$
show that $F\ge\mu$, with $F(x_R)=\mu(x_R)$.
Moreover, $F\widetilde\chi_R=P_R$ throughout that neighborhood.

Choose $e\in T_{x_R}^{1,0}M$ with
$|e|_g=1$ and $|e|_h^2=\mu(x_R)^{-1}$.
All terms in the following calculation are evaluated at $x_R$.
Equations~\eqref{eq:reverse-bochner} and \eqref{eq:logarithmic-error} give
\[
 c\,\sigma(x_R)\bigl(\mu(x_R)-1\bigr)
 \le(\Levi\log F)_{x_R}(e)
 =-(\Levi\log\widetilde\chi_R)_{x_R}(e)
 \le\frac{C\sigma(x_R)}{T_R\chi_R(x_R)}.
\]
Both sides contain the same positive factor $\sigma(x_R)$.
After cancelling it and multiplying by $\chi_R(x_R)$, we obtain
$P_R-\chi_R(x_R)\le C/(cT_R)$, hence
\begin{equation}\label{eq:log-reverse-local}
 P_R\le1+\frac{C}{cT_R}.
\end{equation}
This bound also holds if $P_R\le1$.
For any fixed $x\in M$, the cutoff equals one at $x$ when
$R$ is sufficiently large. Therefore
\[
 \mu(x)=\chi_R(x)\mu(x)\le P_R
 \le1+\frac{C}{cT_R}\longrightarrow1.
\]
Thus $\mu\le1$, which is $g\le h$.

For the other direction assume
$\Lambda=\lambda_{\max}(g^{-1}h)\le L$, and set
$N_R=\max_M(\chi_R\Lambda)$. The same compactness argument
gives a maximum point $y_R$. If $N_R>1$, construct
$F=N_R/\widetilde\chi_R$ using a lower support at $y_R$.
Choose $e\in T_{y_R}^{1,0}M$ with
$|e|_g=1$ and $|e|_h^2=\Lambda(y_R)$, and apply
\eqref{eq:forward-bochner}.
Cancelling $\sigma(y_R)>0$ now gives
\[
 c\bigl(1-\Lambda(y_R)^{-1}\bigr)
 \le\frac{C}{T_R\chi_R(y_R)},\qquad
 \chi_R(y_R)\bigl(\Lambda(y_R)-1\bigr)
 \le\frac{C\Lambda(y_R)}{cT_R}
 \le\frac{CL}{cT_R}.
\]
Consequently $N_R\le1+CL/(cT_R)$, including the case
$N_R\le1$. At any fixed $x$, use $\chi_R(x)=1$ for large $R$
and let $R\to\infty$ to get $\Lambda(x)\le1$.
This proves $h\le g$ and hence equality.
\end{proof}

Unlike the ordinary cutoff estimate \eqref{eq:ordinary-variable},
\eqref{eq:logarithmic-error} retains the factor $(1+r_g)^{-2}$.
After division by the curvature lower bound and multiplication by
the cutoff, the remaining error is $O(T_R^{-1})$ and tends to zero.

\subsection{Proof of Theorem~\ref{thm:hsc-critical}}

To apply Corollary~\ref{thm:critical-positive}, we obtain $h\le Lg$
from the curvature bounds. These bounds compare tangent lengths in terms
of $r_g,r_h$, and integration controls $(1+r_h)/(1+r_g)$.

\begin{lemma}
\label{lem:automatic-bound}
Let $g$ be a complete Hermitian metric and $h$ a Hermitian metric
on $M$. Fix $o\in M$ and put $r_q=d_q(o,\cdot)$ for $q=g,h$.
Suppose that $Q_g=Q_h$ and
\begin{equation}\label{eq:automatic-curvature}
 H_g(x,v)\le\frac{C_g}{(1+r_g(x))^2},\qquad
 H_h(x,v)\ge\frac{c_h}{(1+r_h(x))^2}
 \quad(v\ne0),
\end{equation}
where $C_g,c_h>0$. Set $a=(C_g/c_h)^{1/4}$ and
$b=\max\{1,a\}$. Then
\begin{equation}\label{eq:automatic-domination}
 1+r_h\le b^2(1+r_g),\qquad h\le a^2b^2g.
\end{equation}
\end{lemma}

\begin{proof}
Since $Q_g=Q_h$ and $H_h>0$, the curvature definitions imply
\[
 \frac{|v|_h^4}{|v|_g^4}
 =\frac{H_g(x,v)}{H_h(x,v)}
 \le\frac{C_g}{c_h}
       \frac{(1+r_h(x))^2}{(1+r_g(x))^2}.
\]
Taking fourth roots gives
\begin{equation}\label{eq:automatic-length}
 |v|_h\le a\sqrt{\frac{1+r_h}{1+r_g}}\,|v|_g.
\end{equation}
By the real metric convention in Section~\ref{sec:geometry},
the same inequality holds for real tangent lengths.
It remains to control its distance factor.

Fix $x\ne o$. Completeness of $g$ provides a $g$-unit-speed
minimizing geodesic $\gamma:[0,\ell]\to M$ from $o$ to $x$,
where $\ell=r_g(x)$ and $r_g(\gamma(t))=t$.
The distance function
$\rho(t)=r_h(\gamma(t))$ is absolutely continuous and satisfies
$\rho'\le|\dot\gamma|_h$ almost everywhere, by the triangle
inequality for $d_h$. Hence \eqref{eq:automatic-length} yields
\[
 \frac{d}{dt}\sqrt{1+\rho(t)}
 \le\frac{a}{2\sqrt{1+t}}
 \quad\text{for almost every }t.
\]
Integrating from $0$ to $\ell$, and using $\rho(0)=0$, gives
\[
 \sqrt{1+r_h(x)}
 \le1+a\bigl(\sqrt{1+r_g(x)}-1\bigr)
 \le b\sqrt{1+r_g(x)}.
\]
This also holds at $o$, and proves the distance estimate in
\eqref{eq:automatic-domination}. Substituting it into
\eqref{eq:automatic-length} gives $|v|_h\le ab|v|_g$,
which is the asserted metric bound.
\end{proof}

\begin{proof}[Proof of Theorem~\ref{thm:hsc-critical}]
The upper bound for $H_g$ and the lower bound for $H_h$
give $h\le Lg$ by Lemma~\ref{lem:automatic-bound}.
To apply Corollary~\ref{thm:critical-positive}, it remains
to obtain the required bisectional lower bound.
Polarization, in Lemma~\ref{lem:all-pairs}, gives pointwise
\[
 \Bfull_g\ge\frac{c_g-C_g/2}{(1+r_g)^2}
 \ge-\frac{A}{(1+r_g)^2},\qquad
 A=\max\{C_g/2-c_g,0\}.
\]
The assumed lower bound for $H_g$ and the bound $h\le Lg$
now satisfy the assumptions of
Corollary~\ref{thm:critical-positive}. Thus $g=h$.
\end{proof}

Both Schwarz comparisons use the complete metric $g$.
For $h$, the length comparison uses only its lower bound on
holomorphic sectional curvature.

\subsection{Examples and limitations}

The first two examples realize, respectively, the curvature bounds
of Theorem~\ref{thm:hsc-critical} and the background bounds of
Corollary~\ref{thm:critical-positive} on complete noncompact manifolds.
For positive functions, $f\sim g$ means $f/g\to1$, and $f\asymp g$
means $cg\le f\le Cg$ for fixed $c,C>0$, in the indicated limit.

\begin{example}[A complete surface with positive decaying curvature]
\label{ex:inverse-square-surface}
Fix $0<\alpha<1$ and define on $\R^2$
\[
 q_\alpha=dr^2+f_\alpha(r)^2d\theta^2,\qquad
 f_\alpha(r)=r(1+r^2)^{-\alpha/2}.
\]
Since $f_\alpha(r)/r$ is smooth and even near zero, with value
one at zero, this metric extends smoothly across the origin.
In particular, $f_\alpha(r)=r+O(r^3)$.
Every curve has length at least its radial variation, and radial
segments attain this lower bound. Thus $r$ is the distance from the
origin. Its closed balls are compact, so the metric is complete.

Direct differentiation gives the Gaussian curvature
\begin{equation}\label{eq:surface-curvature-profile}
 K_\alpha(r)=-\frac{f_\alpha''(r)}{f_\alpha(r)}
 =\frac{\alpha[3+(1-\alpha)r^2]}{(1+r^2)^2}>0.
\end{equation}
An orientation equips this surface with a compatible complex structure
\cite[Chapter~2, p.~17]{Ballmann06}, for which $q_\alpha$ is
K\"ahler. Equation~\eqref{eq:real-holomorphic-sectional} gives
$H_{q_\alpha}=K_\alpha$. Formula \eqref{eq:surface-curvature-profile}
therefore gives constants $0<c_\alpha\le C_\alpha$ such that
\[
 \frac{c_\alpha}{(1+r)^2}\le H_{q_\alpha}
 \le\frac{C_\alpha}{(1+r)^2}
\]
everywhere. Thus the two-sided curvature bounds in
Theorem~\ref{thm:hsc-critical} are realized on a complete
noncompact complex manifold of dimension one.
\end{example}

\begin{example}[Complete noncompact backgrounds in every dimension]
\label{ex:inverse-square-product}
Let $(\Sigma_j,q_j)$, $1\le j\le n$, be surfaces from
Example~\ref{ex:inverse-square-surface}, and equip
$M=\prod_{j=1}^n\Sigma_j$ with the product K\"ahler metric
$g=\bigoplus_jq_j$. This metric is complete and noncompact.
If $r_j$ is distance from the chosen origin in the $j$th factor
and $r$ is distance in the product, then $r^2=\sum_jr_j^2$.

The curvature tensor is the direct sum of the surface curvature
tensors, so $\Bfull_g\ge0$. For $v=(v_1,\ldots,v_n)\ne0$,
\[
 H_g(v)=
 \frac{\sum_jH_{q_j}|v_j|_{q_j}^4}
      {(\sum_j|v_j|_{q_j}^2)^2}.
\]
Choose $c>0$ such that $H_{q_j}\ge c(1+r_j)^{-2}$ for every
$j$. Since $r_j\le r$ and
$\sum_j|v_j|_{q_j}^4\ge
n^{-1}(\sum_j|v_j|_{q_j}^2)^2$,
we obtain
\begin{equation}\label{eq:product-critical-lower}
 H_g(v)\ge\frac{c}{n(1+r)^2},\qquad \Bfull_g\ge0.
\end{equation}
These are the background curvature bounds in
Corollary~\ref{thm:critical-positive}.

For $n\ge2$ the product does not, however, satisfy the upper
bound required in Theorem~\ref{thm:hsc-critical}.
Let a point tend to infinity in one factor, keep a second factor
fixed, and take $v$ tangent to that fixed factor.
Then $r\to\infty$ while $H_g(v)$ stays strictly positive and constant.
Thus no bound $H_g\le C(1+r)^{-2}$ can hold.
\end{example}

Replacing the lower bounds in Theorem~\ref{thm:hsc-critical}
by $c_q(1+r_q)^{-3}$ while keeping its upper bound can destroy
even uniform equivalence, as the following example shows.

\begin{example}[Failure under weaker positive lower bounds]
\label{prop:larger-power-failure}
There exist complete K\"ahler metrics $g,h$ on $\C$ with
$g<h$, $Q_g=Q_h>0$, and positive constants $c_q,C_q$ such that
\begin{equation}\label{eq:larger-power-window}
 \frac{c_q}{(1+r_q)^3}\le H_q\le\frac{C_q}{(1+r_q)^2},
 \qquad r_q=d_q(0,\cdot),\quad q=g,h.
\end{equation}
The two metrics are neither uniformly equivalent nor isometric.

To construct them, first write the required curvature identity as an
ordinary differential equation. Set $s=|z|^2$ in the global coordinate
$z$. For a radial metric $q$ with coefficient $q_{z\bar z}=a(s)=e^{v(s)}$,
the identity
$\partial_z\partial_{\bar z}v(s)=v'(s)+sv''(s)=(sv')'$
and the curvature convention of Section~\ref{sec:geometry} give
\begin{equation}\label{eq:radial-curvature-identities}
 ds_q^2=2a(s)|dz|^2,\qquad
 Q_q(\partial_z)=-a(s)(sv')',\qquad
 H_q=-a(s)^{-1}(sv')'.
\end{equation}
For $g_{z\bar z}=e^u$ and $h_{z\bar z}=e^{u+f}$ with $f>0$,
the equation $Q_g=Q_h$ is therefore equivalent to
\[
 (su')'=-\frac{(sf')'}{1-e^{-f}}.
\]
We choose $f$ increasing to infinity, so that $h/g=e^f$ is unbounded.
The integral of the positive function $K$ below will control the growth
of the coefficients and hence completeness. Define
\begin{align}
 f(s)&=\log2+\frac18\int_0^s
          \frac{1-(1+t)^{-1/8}}{t}\,dt,
       \label{eq:explicit-ratio}\\
 G(s)&=(sf')'=\frac1{64}(1+s)^{-9/8},\qquad
 K(s)=\frac{G(s)}{1-e^{-f(s)}},
       \label{eq:explicit-density}\\
 u(s)&=-\int_0^s\log(s/t)K(t)\,dt,\qquad
 g_{z\bar z}=e^{u(s)},\quad h_{z\bar z}=e^{u(s)+f(s)}.
       \label{eq:explicit-metrics}
\end{align}
The function $f$ extends smoothly to zero, with $f'(0)=1/64$.
Since $f\ge\log2$, the denominator defining $K$ is at least $1/2$,
so $K$ is smooth as well. The formula
$u'(s)=-\int_0^1K(s\tau)\,d\tau$ proves smoothness of $u$ at zero.
Thus $g,h$ are smooth positive metrics on $\C$.

By construction, $(su')'=-K$ and
$(s(u+f)')'=-K+G=-e^{-f}K$. Equation~\eqref{eq:radial-curvature-identities}
now gives
\begin{equation}\label{eq:explicit-quartic}
 Q_g(\partial_z)=Q_h(\partial_z)=e^uK>0.
\end{equation}
In complex dimension one this proves equality on every tangent vector.
Also $h/g=e^f>1$.

To verify completeness and the curvature bounds, put
$b=\int_0^\infty K(s)\,ds$.
For $s>0$, we have $G<K<2G$. Since
$\int_0^\infty G\,ds=1/8$, it follows that $1/8<b<1/4$.
Smoothness at zero and $K(s)=O(s^{-9/8})$ at infinity imply that
$c_u=\int_0^\infty\log t\,K(t)\,dt$ is finite. Rearranging the
integral for $u$ gives
\begin{align*}
 u(s)&=-b\log s+c_u-\int_s^\infty\log(t/s)K(t)\,dt,\\
 \int_s^\infty\log(t/s)K(t)\,dt
 &\le Cs^{-1/8}\int_1^\infty(\log y)y^{-9/8}\,dy
 =O(s^{-1/8}).
\end{align*}
Moreover,
$(f-\tfrac18\log s)'=-(1+s)^{-1/8}/(8s)$ is integrable at infinity.
Integrating this derivative gives a constant $c_f$ such that
\begin{equation}\label{eq:explicit-asymptotics}
 u(s)=-b\log s+c_u+O(s^{-1/8}),\qquad
 f(s)=\frac18\log s+c_f+O(s^{-1/8}).
\end{equation}
Hence $g_{z\bar z}\sim e^{c_u}s^{-b}$ and
$h_{z\bar z}\sim e^{c_u+c_f}s^{1/8-b}$.

For a radial metric $q$ with coefficient $a(s)$, distance from the origin is
$\sqrt2\int_0^{\sqrt s}\sqrt{a(\rho^2)}\,d\rho$:
every curve has at least this radial variation, and a radial segment
attains it. The coefficient estimates yield
\[
 r_g\asymp s^{(1-b)/2},\qquad
 r_h\asymp s^{(9/8-b)/2}.
\]
Both distances tend to infinity because $1/8<b<1/4$.
Their sublevel sets are compact, proving completeness.

Since $f(s)\to\infty$, we have $K/G\to1$, and therefore
$K(s)\sim s^{-9/8}/64$. Equations~\eqref{eq:radial-curvature-identities}
and~\eqref{eq:explicit-asymptotics} give
\[
 H_g=e^{-u}K\asymp s^{-(9/8-b)},\qquad
 H_h=e^{-u-2f}K\asymp s^{-(11/8-b)}.
\]
Substituting the distance estimates gives
\begin{equation}\label{eq:explicit-positive-exponents}
 \begin{gathered}
 H_q\asymp r_q^{-\tau_q},\qquad q=g,h,\\
 \tau_g=\frac{2(9/8-b)}{1-b}=2+\frac{1}{4(1-b)},\qquad
 \tau_h=\frac{2(11/8-b)}{9/8-b}=2+\frac{1}{2(9/8-b)}.
 \end{gathered}
\end{equation}
The bounds on $b$ imply $2<\tau_g<\tau_h<3$, proving
\eqref{eq:larger-power-window} outside a compact disk.
On that disk both curvatures are continuous and strictly positive, so adjusting $c_q,C_q$ gives the inequalities on all of $\C$.

By \eqref{eq:explicit-asymptotics},
$h/g=e^f\sim e^{c_f}s^{1/8}\to\infty$, so the metrics are not
uniformly equivalent. To distinguish them up to isometry, put
$z=\rho e^{\sqrt{-1}\theta}$ and $s=\rho^2$. The area element is
$dA_q=2a(s)\rho\,d\rho\,d\theta=a(s)\,ds\,d\theta$, hence
\[
 \int_{\C}H_g\,dA_g=2\pi\int_0^\infty K\,ds=2\pi b,\qquad
 \int_{\C}H_h\,dA_h=2\pi\int_0^\infty(K-G)\,ds=2\pi(b-1/8).
\]
An isometry preserves Gaussian curvature and Riemannian area measure,
so it preserves these finite total curvatures. Their different values
prove that $g$ and $h$ are not isometric.

The failure of uniform equivalence also occurs in every complex dimension.
For $n\ge2$, the product metrics $g_n=g\oplus\cdots\oplus g$ and
$h_n=h\oplus\cdots\oplus h$ on $\C^n$ are complete K\"ahler and satisfy
$Q_{g_n}(V)=Q_{h_n}(V)=\sum_{j=1}^n Q_g(v_j)>0$
for every nonzero tangent vector $V=(v_1,\ldots,v_n)$.
An inequality $h_n\le Lg_n$ with a constant $L>0$ would restrict
on any factor to $h\le Lg$, contradicting $h/g\to\infty$
by \eqref{eq:explicit-asymptotics}.
Thus $g_n$ and $h_n$ are not uniformly equivalent.
\end{example}

Example~\ref{prop:larger-power-failure} weakens the lower bounds to
order $(1+r_q)^{-3}$ while retaining upper bounds of order $(1+r_q)^{-2}$.
If we instead impose
\begin{equation}\label{eq:equal-cubic-bounds}
 \frac{c_q}{(1+r_q)^3}\le H_q\le\frac{C_q}{(1+r_q)^3},
 \qquad q=g,h,
\end{equation}
then Proposition~\ref{prop:profile-equivalence} restores uniform
equivalence under $Q_g=Q_h>0$.

\subsection{Uniform equivalence of metrics}
\label{subsec:critical-equivalence}

The following proposition extends the length argument of
Lemma~\ref{lem:automatic-bound} to comparable $|Q_g|$ and $|Q_h|$,
with $|H_q|$ bounded above and below by positive multiples of
$k(r_q)$ for $q=g,h$.

\begin{proposition}[Uniform equivalence from curvature bounds]
\label{prop:profile-equivalence}
Let $g,h$ be smooth Hermitian metrics on a connected complex manifold.
Fix $o\in M$, and write $r_q=d_q(o,\cdot)$ for $q=g,h$.
Let $k:[0,\infty)\to(0,\infty)$ be continuous and nonincreasing,
and suppose that, for some $C_0\ge1$ and $0\le p<4$,
\begin{equation}\label{eq:profile-ratio}
 \frac{k(t)}{k(s)}
 \le C_0\left(\frac{1+s}{1+t}\right)^p
 \qquad(0\le t\le s).
\end{equation}
Assume that positive constants $a,b,c_q,A_q$ satisfy
\begin{equation}\label{eq:comparable-quartics}
 \begin{split}
 a|Q_g(v)|&\le |Q_h(v)|\le b|Q_g(v)|,\\
 c_qk(r_q(x))&\le |H_q(x,v)|\le A_qk(r_q(x)),
 \qquad q=g,h,
 \end{split}
\end{equation}
for every $x\in M$ and nonzero $v\in T_x^{1,0}M$.
Then $g,h$ are uniformly equivalent: there are constants
$c,C>0$ such that $cg\le h\le Cg$.
In particular, the result applies when $Q_g=Q_h$ and the
holomorphic sectional curvatures are either positive or negative.
No completeness assumption is required. If one metric is complete,
then both are complete.
\end{proposition}

\begin{proof}
We first obtain $h\le Cg$. Put
$\lambda(v)=|v|_h^2/|v|_g^2$.
The curvature definitions and \eqref{eq:comparable-quartics} give
\[
 \lambda(v)^2
 =\frac{|Q_h(v)|}{|Q_g(v)|}
       \frac{|H_g(v)|}{|H_h(v)|}
 \le\frac{bA_g}{c_h}\frac{k(r_g)}{k(r_h)}.
\]
If $r_h\ge r_g$, use \eqref{eq:profile-ratio}. If
$r_h\le r_g$, use the monotonicity of $k$.
Thus, with $C_*=bC_0A_g/c_h$,
\begin{equation}\label{eq:profile-length-start}
 \lambda(v)^2\le C_*\max\left\{1,
           \left(\frac{1+r_h}{1+r_g}\right)^p\right\}.
\end{equation}
It remains to bound the distance ratio in this inequality.

Fix $x\ne o$ and $\delta>0$. By the definition of distance,
there is a piecewise smooth curve $\gamma:[0,L]\to M$ from
$o$ to $x$, parametrized by $g$-arclength, such that
$L\le r_g(x)+\delta$.
Its initial segment gives $r_g(\gamma(t))\le t$.
Its final segment gives
$r_g(x)\le r_g(\gamma(t))+L-t$, and therefore
\[
 \max\{0,t-\delta\}\le r_g(\gamma(t))\le t,\qquad
 1+r_g(\gamma(t))\ge\frac{1+t}{1+\delta}.
\]
This is the substitute for the identity
$r_g(\gamma(t))=t$ used along a minimizing geodesic.

Set $Y(t)=1+r_h(\gamma(t))$.
As in Lemma~\ref{lem:automatic-bound}, the triangle inequality
makes $Y$ absolutely continuous and gives
$Y'\le|\dot\gamma|_h$ almost everywhere.
Taking fourth roots in \eqref{eq:profile-length-start},
which also compares real tangent lengths, gives
\[
 Y'\le A_\delta
       \max\left\{1,\left(\frac{Y}{1+t}\right)^\theta\right\},
 \qquad
 \theta=\frac p4<1,\qquad
 A_\delta=C_*^{1/4}(1+\delta)^\theta.
\]
To compare $Y$ with $1+t$, define $Z(t)=Y(t)/(1+t)$.
Then
\[
 Z'\le\frac{A_\delta\max\{1,Z^\theta\}-Z}{1+t}
 \quad\text{almost everywhere}.
\]
Here the restriction $p<4$ is used: since $\theta<1$, the
negative linear term dominates $A_\delta Z^\theta$ when
$Z$ is large.

For a precise bound choose
$B>\max\{1,A_\delta^{1/(1-\theta)}\}$.
The right side is negative wherever $Z>B$.
Writing $(Z-B)_+=\max\{Z-B,0\}$, the chain rule for absolutely
continuous functions gives
\[
 ((Z-B)_+)'
 =\mathbf1_{\{Z>B\}}Z'\le0
 \quad\text{almost everywhere}.
\]
Since $Z(0)=1$, integration yields $(Z-B)_+=0$ on $[0,L]$.
Letting $B$ decrease to the stated threshold gives
$Y(L)\le\max\{1,A_\delta^{1/(1-\theta)}\}(1+L)$.
Now $Y(L)=1+r_h(x)$ and $L\le r_g(x)+\delta$.
Let $\delta\downarrow0$ to obtain
\begin{equation}\label{eq:profile-distance-bound}
 1+r_h(x)\le B_0(1+r_g(x)),\qquad
 B_0=\max\{1,C_*^{1/(4-p)}\}.
\end{equation}
This also holds at $o$.

Substitution in \eqref{eq:profile-length-start} gives
$\lambda(v)^2\le C_*B_0^p$, hence
$h\le C_*^{1/2}B_0^{p/2}g$.
Interchanging the two metrics and using
$|Q_g|\le a^{-1}|Q_h|$ proves the opposite bound.
Uniformly equivalent metrics have comparable distances and the
same topology, so completeness of one implies completeness of the
other.
\end{proof}

Taking $k(t)=(1+t)^{-3}$, $C_0=1$, and $p=3$ proves uniform
equivalence under $Q_g=Q_h>0$ and \eqref{eq:equal-cubic-bounds}.

\begin{remark}
\label{rem:profile-Ni}\label{rem:critical-asymmetry}
For complete K\"ahler metrics satisfying
$-L_i\le H_{g_i}\le-U_i<0$, Ni's Schwarz estimate
\cite[Theorem~1.4 and the subsequent discussion]{Ni21},
applied to the identity map in both directions, gives
$g_2\le(L_1/U_2)g_1$ and $g_1\le(L_2/U_1)g_2$.
The curvature lower bound needed for the comparison is discussed
in Remark~\ref{rem:LW-Ni}. Ni describes this consequence as a
stability statement. His result imposes no relation between the
two curvature quartics.

Proposition~\ref{prop:profile-equivalence} allows positive curvature
and curvature tending to zero, and requires neither completeness nor
the K\"ahler condition. It instead assumes comparable absolute curvature
quartics and two-sided bounds given by the same function $k$ of the
respective distances.

The two-sided curvature bounds alone do not imply uniform equivalence.
On the unit disk take
$(g_\alpha)_{z\bar z}=(1-|z|^2)^{-\alpha}$, with $\alpha>2$.
Equation~\eqref{eq:radial-curvature-identities} gives
$H_{g_\alpha}=-\alpha(1-|z|^2)^{\alpha-2}$.
The radial distance formula in
Example~\ref{prop:larger-power-failure} gives, as $|z|\to1$,
\[
 r_{g_\alpha}=\sqrt2\int_0^{|z|}(1-t^2)^{-\alpha/2}\,dt
 \sim\frac{\sqrt2}{\alpha-2}(1-|z|^2)^{1-\alpha/2}.
\]
Each metric is complete and satisfies
$c_\alpha(1+r_{g_\alpha})^{-2}
 \le|H_{g_\alpha}|
 \le C_\alpha(1+r_{g_\alpha})^{-2}$ on the whole disk.
Yet for $\alpha>\beta>2$,
$g_\alpha/g_\beta=
(1-|z|^2)^{-(\alpha-\beta)}\to\infty$.
Moreover,
$Q_{g_\alpha}(\partial_z)
 =-\alpha(1-|z|^2)^{-\alpha-2}$, so the absolute curvature
quartics are not uniformly comparable either.
\end{remark}

\section{Weighted exhaustions and curvature decay}\label{sec:weighted}
For a general positive lower bound $H_g\ge c\sigma$, we impose
corresponding bounds on an exhaustion function. A complex Hessian bound
suffices for bounded metric ratios. An additional squared-gradient
bound gives $g\le h$ without a prior bound $g\le Lh$.

\Needspace{9\baselineskip}
\subsection{Weighted Hessian exhaustions and bounded metric ratios}
\begin{definition}[Weighted Hessian exhaustions]
\label{def:weighted-exhaustion}
Let $q$ be a Hermitian metric and $\sigma:M\to(0,\infty)$ continuous.
A \emph{weighted Hessian exhaustion} for $(q,\sigma)$ is a continuous
function $\Psi:M\to[0,\infty)$ with compact sublevel sets
$K_a=\{x:\Psi(x)\le a\}$ for every $a\ge0$, and a constant $C>0$
such that every $x\in M$ has a real $C^2$ local upper support
$\widetilde\Psi$ satisfying
\begin{equation}\label{eq:weighted-hessian-only}
 \widetilde\Psi\ge\Psi,\qquad \widetilde\Psi(x)=\Psi(x),\qquad
 (\Levi\widetilde\Psi)_x(v)\le C\sigma(x)|v|_q^2
 \quad(v\in T_x^{1,0}M).
\end{equation}
It is a \emph{weighted gradient--Hessian exhaustion} if the same
supports can be chosen to satisfy, in addition,
\begin{equation}\label{eq:weighted-exhaustion}
 |\partial\widetilde\Psi_x(v)|^2\le C\sigma(x)|v|_q^2
 \quad(v\in T_x^{1,0}M).
\end{equation}
The support inequality holds near $x$, and all derivative bounds are
at $x$. The constant $C$ is independent of $x$ and may be increased
so that it works in both estimates.
\end{definition}

Compact sublevel sets serve two purposes below: they ensure that
$\eta(\Psi/T)$ has compact support, and that
$\log\rho-\epsilon\Psi$ attains a maximum when $\epsilon>0$ and
$\rho$ is positive, continuous, and bounded above.
Such auxiliary functions also occur in the weighted maximum
principles of Albanese--Al\'{i}as--Rigoli
\cite[Theorems~A$'$ and B$'$]{AAR13}. Their Hessian assumptions concern
real directions. Here we use complex Hessian bounds and local upper
supports.

\begin{proposition}
\label{prop:hessian-bounded}
Let $g,h$ be Hermitian metrics with $Q_g=Q_h$. Assume that
$H_g\ge c\sigma$, where $c>0$ and $\sigma:M\to(0,\infty)$ is continuous,
and that $(g,\sigma)$ admits a weighted Hessian exhaustion. Then:
\begin{enumerate}
\item If $g\le Lh$ for a constant $L>0$, then $g\le h$.
\item If $h\le Lg$ for a constant $L>0$, then $h\le g$.
\end{enumerate}
In particular, uniform equivalence of $g,h$ implies $g=h$.
No completeness, K\"ahler condition, or gradient bound for the
exhaustion is required.
\end{proposition}
\begin{proof}
Write $\mu=\lambda_{\max}(h^{-1}g)$ and
$\Lambda=\lambda_{\max}(g^{-1}h)$, both positive
and continuous. The hypothesis of each part
bounds the corresponding eigenvalue from above. Denote it by $\rho$,
so that $B=\sup_M\log\rho<\infty$.

Fix $\epsilon>0$ and $p\in M$. Choose $a>\Psi(p)$ so large that
$B-\epsilon a<\log\rho(p)-\epsilon\Psi(p)$. Outside the compact
set $K_a$, the function $\log\rho-\epsilon\Psi$ is smaller than
its value at $p$. It therefore attains a global maximum
$M_\epsilon$ at some $x_\epsilon\in K_a$.
Choose the upper support $\widetilde\Psi$ in
\eqref{eq:weighted-hessian-only} at $x_\epsilon$ and set
$F_\epsilon=\exp(M_\epsilon+\epsilon\widetilde\Psi)$.
We have $F_\epsilon\ge\rho$ near $x_\epsilon$ and
$F_\epsilon(x_\epsilon)=\rho(x_\epsilon)$. Moreover,
\[
 (\Levi\log F_\epsilon)_{x_\epsilon}(v)
 =\epsilon(\Levi\widetilde\Psi)_{x_\epsilon}(v)
 \le\epsilon C\sigma(x_\epsilon)|v|_g^2.
\]
Thus $F_\epsilon$ is a positive $C^2$ upper support of $\rho$.
Only the Hessian bound \eqref{eq:weighted-hessian-only} has been used.

For part~(1), take $\rho=\mu$ and choose
$e\in T_{x_\epsilon}^{1,0}M$ with $|e|_g=1$ and
$|e|_h^2=\mu(x_\epsilon)^{-1}$.
If $\mu(x_\epsilon)>1$, \eqref{eq:reverse-bochner} gives
\[
 c\sigma(x_\epsilon)(\mu(x_\epsilon)-1)
 \le (\Levi\log F_\epsilon)_{x_\epsilon}(e)
 \le\epsilon C\sigma(x_\epsilon).
\]
Since $\sigma(x_\epsilon)>0$, we obtain
$\mu(x_\epsilon)\le1+C\epsilon/c$. This bound also holds if
$\mu(x_\epsilon)\le1$.

For part~(2), take $\rho=\Lambda$ and choose
$e\in T_{x_\epsilon}^{1,0}M$ with $|e|_g=1$ and
$|e|_h^2=\Lambda(x_\epsilon)$.
If $\Lambda(x_\epsilon)>1$, \eqref{eq:forward-bochner} gives
\[
 c\sigma(x_\epsilon)(1-\Lambda(x_\epsilon)^{-1})
 \le (\Levi\log F_\epsilon)_{x_\epsilon}(e)
 \le\epsilon C\sigma(x_\epsilon).
\]
Hence $\Lambda(x_\epsilon)\le(1-C\epsilon/c)^{-1}$ for
$0<\epsilon<c/C$, including the case $\Lambda(x_\epsilon)\le1$.

To pass from these estimates to a comparison at an arbitrary fixed
point $y$, use the maximality of $x_\epsilon$ and $\Psi\ge0$:
\[
 \log\rho(y)-\epsilon\Psi(y)
 \le M_\epsilon\le\log\rho(x_\epsilon),\qquad
 \rho(y)\le e^{\epsilon\Psi(y)}\rho(x_\epsilon).
\]
Letting $\epsilon\downarrow0$ gives $\mu(y)\le1$ in part~(1)
and $\Lambda(y)\le1$ in part~(2). These are $g\le h$ and
$h\le g$, respectively.
\end{proof}

To remove the bound $g\le Lh$ in part~(1) of
Proposition~\ref{prop:hessian-bounded}, we replace
$\log\mu-\epsilon\Psi$ by the compactly supported product
$\eta(\Psi/T)\mu$, where $\mu=\lambda_{\max}(h^{-1}g)$.
Differentiating the cutoff introduces a
squared-gradient term, which accounts for the additional condition
in Definition~\ref{def:weighted-exhaustion}.

\subsection{Weighted cutoffs and metric comparison}
We prove Theorem~\ref{thm:weighted-single} using the following
cutoff estimate.

\begin{lemma}[Weighted cutoff estimate]\label{lem:weighted-cutoff}
Suppose $\Psi$ is a weighted gradient--Hessian exhaustion for $(q,\sigma)$,
and let $\eta$ be the cutoff in Lemma~\ref{lem:cutoff}. For $T\ge1$
set
\begin{equation}\label{eq:weighted-cutoff-definition}
 \chi_T=\eta(\Psi/T).
\end{equation}
Then $\chi_T$ has compact support and equals one on every prescribed
compact set for all sufficiently large $T$. At every $x$ with
$\chi_T(x)>0$, it has a $C^2$ lower support $\widetilde\chi_T$
satisfying
\begin{equation}\label{eq:weighted-cutoff-error}
 (\Levi\log\widetilde\chi_T)_x(v)
 \ge-\frac{C_* \sigma(x)}{\chi_T(x)}
       \left(T^{-1}+T^{-2}\right)|v|_q^2,
\end{equation}
where $C_*$ is independent of $T$ and $x$.
\end{lemma}
\begin{proof}
Since $\eta=0$ on $[1,\infty)$,
$\operatorname{supp}\chi_T\subset K_T=\{\Psi\le T\}$, which
is compact. If $K\subset M$ is compact, let $B_K=\max_K\Psi$.
For $T\ge\max\{1,2B_K\}$, we have $\Psi/T\le1/2$ on $K$,
and hence $\chi_T=1$ there.

Fix $x$ with $\chi_T(x)>0$. Choose a local upper support
$\widetilde\Psi$ at $x$ satisfying
\eqref{eq:weighted-hessian-only} and \eqref{eq:weighted-exhaustion}.
The function $\widetilde\chi_T=\eta(\widetilde\Psi/T)$ satisfies
$\widetilde\chi_T\le\chi_T$ near $x$ because $\eta$ is
nonincreasing, and $\widetilde\chi_T(x)=\chi_T(x)$ because
$\widetilde\Psi(x)=\Psi(x)$. It is therefore a $C^2$ lower support,
positive on a sufficiently small neighborhood of $x$.

All quantities in the following calculation are evaluated at $x$. The arguments of $\eta$ and its derivatives are $\Psi(x)/T$:
\begin{align*}
 \Levi\log\widetilde\chi_T(v)
 &=\frac{\eta'}{T\chi_T}\Levi\widetilde\Psi(v)
   +\frac1{T^2}
    \left(\frac{\eta''}{\chi_T}
          -\frac{(\eta')^2}{\chi_T^2}\right)
       |\partial\widetilde\Psi(v)|^2\\
 &\ge-\frac{C_\Psi \sigma(x)}{\chi_T(x)}
   \left(\frac{|\eta'|}{T}
    +\frac{|\eta''|+(\eta')^2/\eta}{T^2}\right)|v|_q^2.
\end{align*}
Here $C_\Psi$ is the uniform constant in the two support bounds. The first term is estimated using $\eta'\le0$.
Let $C_\eta$ bound
$|\eta'|+|\eta''|+(\eta')^2/\eta$ where $\eta>0$, as in
Lemma~\ref{lem:cutoff}. Taking $C_*=C_\Psi C_\eta$ proves
\eqref{eq:weighted-cutoff-error}, with $C_*$ independent of $T$ and $x$.
\end{proof}

\begin{proof}[Proof of Theorem~\ref{thm:weighted-single}]
Let $\mu=\lambda_{\max}(h^{-1}g)$. We first prove $\mu\le1$,
which is equivalent to $g\le h$. Use the cutoff in
Lemma~\ref{lem:weighted-cutoff}, and put
$\epsilon_T=C_*(T^{-1}+T^{-2})$.
For all sufficiently large $T$, the cutoff equals one at a fixed
reference point. Thus the continuous function $\chi_T\mu$ has a
positive maximum $P_T$ on its compact support. Denote a maximum point
by $x_T$. Then $\chi_T(x_T)>0$.

Choose the lower support $\widetilde\chi_T$ at $x_T$ from
Lemma~\ref{lem:weighted-cutoff}. Near $x_T$,
\begin{equation}\label{eq:weighted-upper-support}
 F_T=\frac{P_T}{\widetilde\chi_T}\ge\mu,
 \qquad F_T(x_T)=\mu(x_T).
\end{equation}
Hence $F_T$ is a positive $C^2$ upper support of $\mu$, to which
\eqref{eq:reverse-bochner} applies. If $P_T>1$, then
$\mu(x_T)>1$. Choose $e\in T_{x_T}^{1,0}M$ with $|e|_g=1$ and
$|e|_h^2=\mu(x_T)^{-1}$. We obtain
\[
 c\sigma(x_T)(\mu(x_T)-1)
 \le (\Levi\log F_T)_{x_T}(e)
 =-(\Levi\log\widetilde\chi_T)_{x_T}(e)
 \le\frac{\epsilon_T\sigma(x_T)}{\chi_T(x_T)}.
\]
Cancel $\sigma(x_T)>0$ and multiply by $\chi_T(x_T)$. Since
$\chi_T(x_T)\le1$, this gives
\begin{equation}\label{eq:weighted-reverse-local}
 P_T\le\chi_T(x_T)+\epsilon_T/c\le1+\epsilon_T/c.
\end{equation}
The last bound also holds if $P_T\le1$. At any fixed $y\in M$,
Lemma~\ref{lem:weighted-cutoff} gives $\chi_T(y)=1$ for all
sufficiently large $T$. Consequently $\mu(y)\le P_T\le1+\epsilon_T/c$. Letting $T\to\infty$ proves $g\le h$.

If also $h\le Lg$, the given exhaustion satisfies the weaker
Hessian condition. Proposition~\ref{prop:hessian-bounded}(2) therefore
gives $h\le g$, and hence $g=h$.
\end{proof}

\begin{corollary}
\label{cor:abstract-symmetric}
Let $g,h$ be Hermitian metrics with $Q_g=Q_h$. Suppose that for
each $q=g,h$ there is a positive continuous function $\sigma_q$, a
weighted gradient--Hessian exhaustion for $(q,\sigma_q)$, and a constant
$c_q>0$ such that $H_q\ge c_q\sigma_q$ in every nonzero direction.
Then $g=h$.
\end{corollary}
\begin{proof}
Apply Theorem~\ref{thm:weighted-single} to $(g,h)$ to obtain
$g\le h$, and to $(h,g)$ to obtain $h\le g$.
\end{proof}

In Corollary~\ref{cor:abstract-symmetric}, the weights $\sigma_g,
\sigma_h$ and the two exhaustions may be chosen independently.

On a compact manifold one can take $\Psi=0$. Every pair of Hermitian
metrics is then uniformly equivalent, and
Proposition~\ref{prop:hessian-bounded} recovers rigidity under
$Q_g=Q_h>0$ from \cite[Corollary~1.4]{XYY}.

\subsection{Radial exhaustions and curvature decay}
To prove Theorem~\ref{thm:weighted-symmetric} and
Corollary~\ref{cor:weighted-sectionals}, we construct exhaustions by
integrating the radial curvature weight. Divergence of the integral
gives an exhaustion. The distance Hessian estimate in
Lemma~\ref{lem:radial-hessian} and monotonicity of the weight control
the complex Hessian, while an additional size bound controls the gradient.

\begin{proposition}\label{prop:radial-exhaustion}
In the setting of Lemma~\ref{lem:radial-hessian}, let
$k:[0,\infty)\to(0,\infty)$ be nonincreasing and $C^1$, with
$\int_1^\infty t k(t)\,dt=\infty$. Then
\begin{equation}\label{eq:radial-exhaustion}
 \Psi(x)=F(r(x)),\qquad F(s)=\int_0^s t k(t)\,dt
\end{equation}
is a weighted Hessian exhaustion for $(q,k(r))$. If, in addition,
\begin{equation}\label{eq:radial-gradient-size}
 S_k:=\sup_{t\ge0}(1+t)^2k(t)<\infty,
\end{equation}
then $\Psi$ is a weighted gradient--Hessian exhaustion.
\end{proposition}
\begin{proof}
Since $k>0$, the function $F$ is strictly increasing, and the integral
assumption gives $F(s)\to\infty$. For each $a\ge0$, its sublevel set is
$\{\Psi\le a\}=\{r\le F^{-1}(a)\}$. This closed ball is compact by
completeness and the Hopf--Rinow theorem.

Fix $x\ne o$ and write $s=r(x)$. Choose the distance upper support
$\widetilde r$ from Lemma~\ref{lem:radial-hessian}, with constants
$C_A,C_0$ such that, at $x$, $\Levi\widetilde r(v)\le
C_A|v|_q^2/s$ and $|\partial\widetilde r(v)|^2\le C_0|v|_q^2$.
The function $F(\widetilde r)$ is an upper support of $\Psi$ at $x$:
$F$ is increasing, $\widetilde r\ge r$, and $\widetilde r(x)=s$.
Since $F'(s)=sk(s)$, $F''(s)=k(s)+sk'(s)$, and $k'\le0$, at $x$ we have
\begin{equation}\label{eq:profile-hessian}
\begin{aligned}
 \Levi F(\widetilde r)(v)
 &=sk(s)\Levi\widetilde r(v)
   +\bigl(k(s)+sk'(s)\bigr)|\partial\widetilde r(v)|^2\\
 &\le C_Ak(s)|v|_q^2+k(s)|\partial\widetilde r(v)|^2\\
 &\le(C_A+C_0)k(s)|v|_q^2.
\end{aligned}
\end{equation}
This argument includes cut points, because the upper supports and their
uniform bounds are provided by Lemma~\ref{lem:radial-hessian}.

At $o$, use real normal coordinates $y$, in which $r=|y|$. For $y\ne0$,
\[
 \partial_i\Psi=k(|y|)y_i,\qquad
 \partial_{ij}\Psi=k(|y|)\delta_{ij}
       +k'(|y|)\frac{y_i y_j}{|y|}.
\]
Because $k\in C^1$, the last term tends to zero as $y\to0$.
Thus $\Psi$ is $C^2$ near $o$, with $d\Psi(o)=0$ and
$\operatorname{Hess}_{q_{\R}}\Psi(o)=k(0)q_{\R}$.
By \eqref{eq:real-complex-hessian}, $\Levi\Psi_o(v)=k(0)|v|_q^2$.
Together with \eqref{eq:profile-hessian} and compactness of the sublevel
sets, this proves that $\Psi$ is a weighted Hessian exhaustion for
$(q,k(r))$.

If \eqref{eq:radial-gradient-size} holds, the same upper support at
$x\ne o$ also satisfies
\begin{equation}\label{eq:profile-gradient}
\begin{aligned}
 |\partial F(\widetilde r)(v)|^2
 &=s^2k(s)^2|\partial\widetilde r(v)|^2\\
 &\le C_0s^2k(s)^2|v|_q^2
 \le C_0S_k k(s)|v|_q^2,
\end{aligned}
\end{equation}
where the last inequality uses $s^2k(s)\le S_k$.
At $o$ the gradient vanishes. Hence these supports satisfy
\eqref{eq:weighted-exhaustion} as well, and $\Psi$ is a weighted
gradient--Hessian exhaustion.
\end{proof}

\begin{proof}[Proof of Theorem~\ref{thm:weighted-symmetric}]
For each $q=g,h$, the bisectional bound in
\eqref{eq:weighted-positive-hypotheses} permits us to apply
Proposition~\ref{prop:radial-exhaustion}. The two conditions in
\eqref{eq:profile-assumptions} show that
$\Psi_q=\int_0^{r_q}t k_q(t)\,dt$ is a weighted gradient--Hessian
exhaustion for $(q,k_q(r_q))$. Since $H_q\ge c_qk_q(r_q)$,
Corollary~\ref{cor:abstract-symmetric} gives $g=h$.
The two exhaustions are constructed independently, with no comparison
of $r_g$ and $r_h$.
\end{proof}

\begin{proof}[Proof of Corollary~\ref{cor:weighted-sectionals}]
For $q=g,h$, set $k_q(t)=(1+t)^{-2}[\log(e+t)]^{-\alpha_q}$.
This function is positive, $C^1$, and nonincreasing, and
$(1+t)^2k_q(t)\le1$. Moreover,
$t k_q(t)\sim[t(\log t)^{\alpha_q}]^{-1}$ as $t\to\infty$.
Integration after the substitution $u=\log t$ shows that
$\int_1^\infty t k_q(t)\,dt=\infty$ for $0\le\alpha_q\le1$.
Thus \eqref{eq:profile-assumptions} holds.

Apply Lemma~\ref{lem:all-pairs} pointwise to
\eqref{eq:weighted-log-bounds}. Since $\beta_q\ge0$, it gives
\[
 \Bfull_q\ge c_q k_q(r_q)
 -\frac{C_q}{2(1+r_q)^2[\log(e+r_q)]^{\beta_q}}
 \ge-\frac{C_q}{2(1+r_q)^2}.
\]
Theorem~\ref{thm:weighted-symmetric} now applies with these two
functions $k_g,k_h$, whose exponents may differ.
\end{proof}

For $k(t)=(1+t)^{-2}[\log(e+t)]^{-\alpha}$, the function $F$
in \eqref{eq:radial-exhaustion} satisfies
\begin{equation}\label{eq:log-profile-growth}
 F(r)\sim
 \begin{cases}
 \displaystyle\frac{(\log r)^{1-\alpha}}{1-\alpha},&0\le\alpha<1,\\[4pt]
 \log\log r,&\alpha=1,
 \end{cases}
 \qquad r\longrightarrow\infty.
\end{equation}
The endpoint $\alpha=1$ is included because $F(r)$ still tends to
infinity. The corollary allows different logarithmic exponents in the
upper and lower bounds. The next example realizes equal exponents
on complete noncompact surfaces.

\begin{example}[Surfaces with logarithmic curvature decay]
\label{ex:logarithmic-surface}
For each $0<\alpha\le1$ we construct a complete metric on the real
plane whose Gaussian curvature is bounded above and below by positive
multiples of $(1+r)^{-2}[\log(e+r)]^{-\alpha}$.
For a metric $dr^2+f(r)^2d\theta^2$, the curvature is $K=-f''/f$.
We choose $f'=\varphi_\alpha$ so that
$-\varphi_\alpha'/(r\varphi_\alpha)$ has the desired decay, and then
prove $f\sim r\varphi_\alpha$.
In polar coordinates $(r,\theta)$, put $L(r)=\log(e+r^2)$ and
\[
 \varphi_\alpha(r)=
 \begin{cases}
 \exp\{-b[L(r)^{1-\alpha}-1]\},&0<\alpha<1,\\
 L(r)^{-b},&\alpha=1,
 \end{cases}
 \qquad b>0.
\]
Define $f(r)=\int_0^r\varphi_\alpha(t)\,dt$ and
$q_{\R}=dr^2+f(r)^2d\theta^2$ for $r>0$.
The function $\varphi_\alpha$ is smooth and even, with
$\varphi_\alpha(0)=1$. Hence $f(r)=r a(r^2)$ for a smooth function
$a$ with $a(0)=1$. In Cartesian coordinates $x=r\cos\theta$,
$y=r\sin\theta$,
\[
 q_{\R}=dx^2+dy^2+
 \frac{f(r)^2-r^2}{r^4}(x\,dy-y\,dx)^2.
\]
The last coefficient is a smooth function of $r^2$, since
$a(r^2)^2-1$ is divisible by $r^2$. Thus $q_{\R}$ extends smoothly
and is positive definite at the origin. Every curve from the origin
to radius $r$ has length at least $r$, and a radial segment has length
$r$. Therefore $r$ is the distance to the origin. Its closed balls
are compact disks, so the Hopf--Rinow theorem gives completeness.

The Gaussian curvature is
$K=-f''/f=-\varphi_\alpha'/f>0$ for $r>0$. Direct differentiation gives
\begin{equation}\label{eq:logarithmic-surface-derivative}
 -\frac{\varphi_\alpha'(r)}{r\varphi_\alpha(r)}=
 \begin{cases}
 \displaystyle\frac{2b(1-\alpha)}{(e+r^2)L(r)^\alpha},&0<\alpha<1,\\[5pt]
 \displaystyle\frac{2b}{(e+r^2)L(r)},&\alpha=1.
 \end{cases}
\end{equation}
Since $f(r)/r\to1$ at the origin, this also gives
$K(0)=2b(1-\alpha)/e$ for $\alpha<1$ and $K(0)=2b/e$ for
$\alpha=1$.

Equation~\eqref{eq:logarithmic-surface-derivative} implies
$r\varphi_\alpha'/\varphi_\alpha\to0$ as $r\to\infty$.
Consequently $(\log\varphi_\alpha)'\ge-1/(2r)$ for all sufficiently
large $r$. Integration gives $\varphi_\alpha(r)\ge Cr^{-1/2}$ there,
so both $r\varphi_\alpha(r)$ and $f(r)$ tend to infinity.
Also $(r\varphi_\alpha)'=\varphi_\alpha
(1+r\varphi_\alpha'/\varphi_\alpha)>0$ for large $r$. L'H\^opital's
rule therefore applies and yields
\[
 \lim_{r\to\infty}\frac{f(r)}{r\varphi_\alpha(r)}
 =\lim_{r\to\infty}
   \frac{1}{1+r\varphi_\alpha'(r)/\varphi_\alpha(r)}=1.
\]
Using $K=(r\varphi_\alpha/f)
[-\varphi_\alpha'/(r\varphi_\alpha)]$ and
\eqref{eq:logarithmic-surface-derivative}, we obtain
\[
 K(r)\sim
 \begin{cases}
 \displaystyle\frac{2b(1-\alpha)}{r^2[\log(e+r^2)]^\alpha},
       &0<\alpha<1,\\[5pt]
 \displaystyle\frac{2b}{r^2\log(e+r^2)},&\alpha=1.
 \end{cases}
\]
These estimates give the asserted bounds outside a disk. Positivity
and continuity of $K$, including its value at the origin, extend the
bounds to the whole surface after adjusting the constants.

As in Example~\ref{ex:inverse-square-surface}, the orientation and
$q_{\R}$ give a compatible complex structure and a K\"ahler metric $q$
with $H_q=K$. These complete noncompact Riemann surfaces realize
the curvature bounds in Corollary~\ref{cor:weighted-sectionals}
with $\beta=\alpha$.
Example~\ref{ex:inverse-square-surface} gives the case $\alpha=0$.
\end{example}

The logarithmic cutoff of Section~\ref{sec:critical} also proves
Corollary~\ref{cor:weighted-sectionals} when $\alpha_g,\alpha_h<1$.
For the comparison $g\le h$, set $r=r_g$, $\alpha=\alpha_g$,
$\mu=\lambda_{\max}(h^{-1}g)$, and
$\sigma=(1+r)^{-2}[\log(e+r)]^{-\alpha}$.
For $R\ge2$, put $T_R=\log(1+R^2)$ and
$\chi_R=\eta(\log(1+r^2)/T_R)$. Let $P_R=\max\chi_R\mu$.
If $P_R>1$, its maximum point $x_R$ satisfies
$\chi_R(x_R)>0$, hence $r(x_R)<R$. Therefore
\eqref{eq:reverse-bochner} and \eqref{eq:logarithmic-error} give
\[
 \chi_R(x_R)(\mu(x_R)-1)
 \le\frac{C[\log(e+r(x_R))]^\alpha}{T_R}
 \le C'T_R^{\alpha-1}.
\]
Since $\chi_R\le1$, it follows that $P_R\le1+C'T_R^{\alpha-1}$,
also when $P_R\le1$. If $\alpha<1$, this error tends to zero.
We obtain $g\le h$. Exchanging $g,h$ gives $h\le g$ when
$\alpha_h<1$. Thus the original cutoff proves
Corollary~\ref{cor:weighted-sectionals} if both exponents are less than $1$.

At $\alpha=1$, the error bound no longer tends to zero. Instead,
$\Psi_1(r)=\log\log(e+r^2)$ tends to infinity and satisfies
$\Psi_1'(r)=2r/[(e+r^2)\log(e+r^2)]$ and
$\Psi_1''(r)\le2/[(e+r^2)\log(e+r^2)]$.
Lemma~\ref{lem:radial-hessian} then gives both estimates in
Definition~\ref{def:weighted-exhaustion} with
$\sigma=(1+r)^{-2}[\log(e+r)]^{-1}$.
Thus $\eta(\Psi_1/T)$ also proves the endpoint comparison.
Proposition~\ref{prop:radial-exhaustion} supplies such a function
directly from $k$, including the endpoint in
\eqref{eq:log-profile-growth}.

If $\int_1^\infty tk(t)\,dt<\infty$, the radial function in
\eqref{eq:radial-exhaustion} is bounded. This occurs for
$k(t)=(1+t)^{-2}[\log(e+t)]^{-\alpha}$ with $\alpha>1$, and for
$k(t)=(1+t)^{-p}$ with $p>2$. For the latter weights, the gradient
bound also excludes nonradial exhaustions, as follows.

\begin{remark}[A restriction imposed by the gradient bound]
\label{rem:gradient-integrability}
Let $q$ be a complete Hermitian metric on a noncompact complex manifold,
let $r=d_q(o,\cdot)$, and let
$k:[0,\infty)\to(0,\infty)$ be continuous. If
$\int_0^\infty\sqrt{k(t)}\,dt<\infty$, there is no continuous
function $\Psi:M\to[0,\infty)$ with compact sublevel sets that admits,
at every point, a local $C^2$ upper support satisfying
\eqref{eq:weighted-exhaustion} with $\sigma=k(r)$ and a uniform constant $C$.
Indeed, choose a unit-speed minimizing geodesic ray $\gamma$ from
$o$, so $r(\gamma(t))=t$. Put $u(t)=\Psi(\gamma(t))$ and
$A(t)=\sqrt{2C}\int_0^t\sqrt{k(s)}\,ds$.
At each $t$, choose an upper support satisfying
\eqref{eq:weighted-exhaustion}. Its restriction to $\gamma$ is an
upper support of $u$ with derivative at most $A'(t)$. The factor
$\sqrt2$ follows from $|\dot\gamma^{1,0}|_q^2=1/2$.
We claim that
\begin{equation}\label{eq:gradient-ray-bound}
 \Psi(\gamma(R))\le\Psi(o)+\sqrt{2C}
                \int_0^R\sqrt{k(t)}\,dt\qquad(R\ge0).
\end{equation}
If this inequality failed, one could choose
$\epsilon>0$ such that
$u(R)-A(R)-\epsilon R>u(0)$. The continuous function
$u-A-\epsilon t$ would then attain its minimum on $[0,R]$ at some
$t_0<R$. Choose such an upper support $\widetilde\Psi$ at $\gamma(t_0)$.
Then $\widetilde\Psi\circ\gamma-A-\epsilon t$ also has a minimum
at $t_0$ from the right, so its right derivative is nonnegative.
The gradient bound makes that derivative at most $-\epsilon$, a
contradiction. The right-hand side of
\eqref{eq:gradient-ray-bound} is bounded under the integral assumption,
whereas $\gamma$ leaves every compact set. This contradicts compactness
of the sublevel sets of $\Psi$.

In particular, for $k(t)=(1+t)^{-p}$ with $p>2$, no weighted
gradient--Hessian exhaustion for $(q,k(r))$ exists, whether radial or not.
This restriction comes from the gradient bound
\eqref{eq:weighted-exhaustion} and does not apply to weighted Hessian
exhaustions alone.
\end{remark}

\section{Negative curvature comparison and rigidity}\label{sec:negative}
\subsection{Schwarz estimates under negative curvature bounds}
We apply Proposition~\ref{prop:upper-support-bochner} to holomorphic
maps under negative curvature bounds, and then use the identity map
to study metric rigidity. For $f:(M,g)\to(N,h)$, let $\Lambda_f$ be
the largest eigenvalue of $f^*h$ with respect to $g$. Thus
$\Lambda_f(x)=\max_{|v|_g=1}|df_x(v)|_h^2$, and
$f^*h\le\kappa g$ is equivalent to $\Lambda_f\le\kappa$.

\begin{theorem}
\label{thm:main-negative}
Let $(M,g)$ be complete K\"ahler with usual bisectional curvature
bounded below, let $(N,h)$ be Hermitian, and let $f:M\to N$ be
holomorphic. Suppose there are constants $K_0>0$ and $\kappa\ge0$
such that
\begin{equation}\label{eq:intro-negative}
 H_g(v)\ge\kappa H_h(df(v)),\qquad H_h(df(v))\le-K_0
\end{equation}
whenever $df(v)\ne0$. Then $f^*h\le\kappa g$. For $\kappa=0$,
the map is constant.
\end{theorem}
\begin{proof}
Choose $\chi_R$ from Lemma~\ref{lem:cutoff} and set
$P_R=\max_M\chi_R\Lambda_f$. This maximum exists because $\chi_R$
has compact support and $\Lambda_f$ is continuous.
If $P_R\le\kappa$, the required bound on $P_R$ already holds.
Otherwise choose a maximum point $x_R$ and a vector $e$ such that
$|e|_g=1$ and $|df_{x_R}(e)|_h^2=\Lambda_f(x_R)=:\Lambda>\kappa$.
Set $s=df(e)/\sqrt\Lambda$ and
$F=P_R/\widetilde\chi_R$, using the local lower support of $\chi_R$
as in \eqref{eq:constructed-upper}. Then $F$ is an upper support
of $\Lambda_f$ at $x_R$.

All the following derivative inequalities are evaluated at $x_R$.
Applying \eqref{eq:upper-bochner-log} to $df$ gives
\begin{align}
 \Levi\log F(e)
 &\ge R^g(e,\bar e,e,\bar e)
       -R^h(df(e),\overline{df(e)},s,\bar s)\notag\\
 &=H_g(e)-\Lambda H_h(df(e))\notag\\
 &\ge(\Lambda-\kappa)\bigl(-H_h(df(e))\bigr).
 \label{eq:negative-bochner}
\end{align}
The factor $\Lambda$ follows from $|df(e)|_h^2=\Lambda$.
Since $\Lambda-\kappa>0$ and $-H_h(df(e))\ge K_0>0$,
Lemma~\ref{lem:cutoff} and \eqref{eq:constant-log} yield
\[
 K_0(\Lambda-\kappa)
 \le\Levi\log F(e)
 \le\frac{\varepsilon_R}{\chi_R(x_R)}.
\]
Multiplying by $\chi_R(x_R)\le1$ gives, also when $P_R\le\kappa$,
\begin{equation}\label{eq:negative-local}
 P_R\le\kappa+\frac{\varepsilon_R}{K_0}.
\end{equation}
For any fixed $x$, we have $\chi_R(x)=1$ for all sufficiently
large $R$, and hence $\Lambda_f(x)\le P_R$. Letting $R\to\infty$
proves $f^*h\le\kappa g$. When $\kappa=0$, this gives $df=0$,
so $f$ is constant by connectedness.
\end{proof}

We next allow $-H_h(f(x),df_xv)\ge c\sigma(x)$, where $\sigma>0$
is defined on the domain $M$. We combine this bound in
\eqref{eq:negative-bochner} with the cutoff error estimate in
Lemma~\ref{lem:weighted-cutoff}.

\begin{theorem}
\label{thm:negative-weighted-comparison}
Let $(M,g)$ and $(N,h)$ be Hermitian manifolds, and let $f:M\to N$
be holomorphic. Suppose $(g,\sigma)$ admits a weighted gradient--Hessian
exhaustion, where $\sigma:M\to(0,\infty)$ is continuous.
If constants $c>0$ and $\kappa\ge0$ satisfy
\begin{equation}\label{eq:negative-weighted-witness}
 H_g(x,v)\ge\kappa H_h(f(x),df_xv),\qquad
 H_h(f(x),df_xv)\le-c\sigma(x)
\end{equation}
whenever $df_xv\ne0$, then $f^*h\le\kappa g$.
For $\kappa=0$, the map is constant.
\end{theorem}
\begin{proof}
Use $\chi_T$ from Lemma~\ref{lem:weighted-cutoff} and set
$P_T=\max_M\chi_T\Lambda_f$. Compact support ensures that
the maximum exists. If $P_T>\kappa$, choose a maximum point $x_T$
and a vector $e$ with $|e|_g=1$ and
$|df_{x_T}(e)|_h^2=\Lambda_f(x_T)=:\Lambda$.
As in \eqref{eq:weighted-upper-support},
$F=P_T/\widetilde\chi_T$ is an upper support of $\Lambda_f$
at $x_T$. The calculation in \eqref{eq:negative-bochner} and
the error bound \eqref{eq:weighted-cutoff-error}, both at $x_T$, give
\[
 c\sigma(x_T)(\Lambda-\kappa)
 \le\Levi\log F(e)
 \le\frac{C_* \sigma(x_T)}{\chi_T(x_T)}(T^{-1}+T^{-2}).
\]
Cancelling $\sigma(x_T)>0$ and using $\chi_T\le1$, we obtain
\[
 P_T\le\kappa\chi_T(x_T)+\frac{C_*}{c}(T^{-1}+T^{-2})
 \le\kappa+\frac{C_*}{c}(T^{-1}+T^{-2}).
\]
This bound also holds if $P_T\le\kappa$. For every fixed $x$,
Lemma~\ref{lem:weighted-cutoff} gives $\chi_T(x)=1$ for large $T$,
so $\Lambda_f(x)\le P_T$. Letting $T\to\infty$ proves
$f^*h\le\kappa g$. When $\kappa=0$, we obtain $\Lambda_f=0$
and $df=0$, so connectedness makes $f$ constant.
\end{proof}

\begin{corollary}
\label{cor:negative-radial}
Let $(M,g)$ be complete K\"ahler, fix $o\in M$, and write
$r_g=d_g(o,\cdot)$. Suppose $\Bfull_g\ge-A(1+r_g)^{-2}$ for
some $A\ge0$, and let $k:[0,\infty)\to(0,\infty)$ be
nonincreasing and $C^1$, satisfying \eqref{eq:profile-assumptions}.
For a holomorphic map $f:(M,g)\to(N,h)$ with Hermitian target,
suppose
\[
 H_g(x,v)\ge\kappa H_h(f(x),df_xv),\qquad
 H_h(f(x),df_xv)\le-c\,k(r_g(x))
\]
whenever $df_xv\ne0$, where $c>0$ and $\kappa\ge0$.
Then $f^*h\le\kappa g$. This includes
$k(t)=(1+t)^{-2}[\log(e+t)]^{-\alpha}$ for $0\le\alpha\le1$.
\end{corollary}
\begin{proof}
Proposition~\ref{prop:radial-exhaustion} gives the weighted
gradient--Hessian exhaustion
$\Psi_g(x)=\int_0^{r_g(x)}tk(t)\,dt$ for $\sigma=k(r_g)$.
Apply Theorem~\ref{thm:negative-weighted-comparison}.
\end{proof}

In Corollary~\ref{cor:negative-radial}, the target curvature is
bounded using $r_g(x)$, the distance on $(M,g)$. For $k(t)=(1+t)^{-2}$,
the condition is $H_h(f(x),df_xv)\le-c(1+r_g(x))^{-2}$.
The cutoff $\chi_R$ of Lemma~\ref{lem:log-distance-cutoff} then gives
\[
 \max_M\chi_R\Lambda_f\le\kappa+\frac{C}{c\log(1+R^2)},
\]
by \eqref{eq:negative-bochner} and \eqref{eq:logarithmic-error}.
Here $R\ge2$ is the cutoff parameter, and $\chi_R$ is supported in
$\overline B_g(o,R)$. Letting $R\to\infty$ as in the proof of
Corollary~\ref{thm:critical-positive} gives $f^*h\le\kappa g$.
A bound using the target distance $r_h(f(x))$, where
$r_h=d_h(f(o),\cdot)$, does not by itself give the required bound
using $r_g(x)$.

\subsection{Equality of holomorphic sectional curvatures}
For $\Id:(M,g)\to(M,h)$, the equality $H_h=H_g$ turns
$H_g\le-c_g\sigma_g$ into the target curvature bound required by
Theorem~\ref{thm:negative-weighted-comparison}.
Reversing the two metrics gives the opposite comparison.
The curvature bounds may therefore use each metric's own distance.

\begin{corollary}
\label{cor:negative-weighted-equality}
Let $g,h$ be Hermitian metrics on the same complex manifold with
$H_g=H_h$. For each $q=g,h$, suppose $(q,\sigma_q)$ admits a weighted
gradient--Hessian exhaustion, where $\sigma_q>0$ is continuous, and
$H_q\le-c_q\sigma_q$ in every nonzero direction for a constant $c_q>0$.
Then $g=h$.

In particular, if $g,h$ are complete K\"ahler metrics with
$H_g=H_h$, either of the following conditions implies $g=h$:
\begin{enumerate}
\item There are constants $K_1\ge K_0>0$ such that
$-K_1\le H_g=H_h\le-K_0$.
\item For each $q=g,h$, constants $C_q,c_q>0$ and
$0\le\alpha_q\le1$ satisfy
\[
 -\frac{C_q}{(1+r_q)^2}\le H_q\le
 -\frac{c_q}{(1+r_q)^2[\log(e+r_q)]^{\alpha_q}}.
\]
\end{enumerate}
\end{corollary}
\begin{proof}
For $\Id:(M,g)\to(M,h)$, the equality
$H_h(x,v)=H_g(x,v)\le-c_g\sigma_g(x)$ verifies
\eqref{eq:negative-weighted-witness} with $\kappa=1$.
Theorem~\ref{thm:negative-weighted-comparison} gives $h\le g$.
For $\Id:(M,h)\to(M,g)$, use
$H_g(x,v)=H_h(x,v)\le-c_h\sigma_h(x)$ to obtain $g\le h$.
No comparison of $r_g$ and $r_h$ is needed.

For~(1), Lemma~\ref{lem:all-pairs}, specifically
\eqref{eq:uniform-full-bound}, gives
$\Bfull_q\ge-3K_1/2+K_0/2$ for $q=g,h$.
Apply Theorem~\ref{thm:main-negative} to the two identity maps.
For~(2), the same lemma gives
$\Bfull_q\ge-3C_q/[2(1+r_q)^2]$.
Proposition~\ref{prop:radial-exhaustion} then provides
\[
 \Psi_q(x)=\int_0^{r_q(x)}
 \frac{t\,dt}{(1+t)^2[\log(e+t)]^{\alpha_q}},
 \qquad q=g,h,
\]
as weighted gradient--Hessian exhaustions for
$\sigma_q=(1+r_q)^{-2}[\log(e+r_q)]^{-\alpha_q}$.
Theorem~\ref{thm:negative-weighted-comparison}, applied to
$\Id:(M,g)\to(M,h)$ and $\Id:(M,h)\to(M,g)$, gives $g=h$.
\end{proof}

\begin{corollary}[Classical rigidity in higher dimensions]
\label{cor:negative-classical}
Let $g,h$ be complete K\"ahler metrics on the same connected complex
manifold of complex dimension at least two. If $H_g=H_h<0$ in every
nonzero direction, then $g=h$.
\end{corollary}
\begin{proof}
Kulkarni's theorem \cite{Kulkarni74}, recalled in
\cite[p.~103]{KobTsu77}, implies that either $g=h$ or the common
holomorphic sectional curvature is constant. If $H_g=H_h\equiv c<0$,
part~(1) of Corollary~\ref{cor:negative-weighted-equality}, with
$K_0=K_1=-c$, gives $g=h$.
\end{proof}

\begin{remark}
\label{rem:negative-scope}
Corollary~\ref{cor:negative-classical} also follows from Kulkarni's
theorem and Ni's metric comparison
\cite[Theorem~1.4 and its application]{Ni21}.
Indeed, in the remaining case $H_g=H_h\equiv c<0$, that comparison
gives $h\le g$ and $g\le h$, since the ratio of the curvature bounds
is $(-c)/(-c)=1$.
Royden's Schwarz lemma \cite{Roy80} and the result of
Chen--Nie \cite[Theorem~1.6]{CN22} also yield this constant-curvature
comparison.
Theorems~\ref{thm:main-negative}
and~\ref{thm:negative-weighted-comparison} additionally apply to
general holomorphic maps and in complex dimension one.

The role of completeness in part~(1) of
Corollary~\ref{cor:negative-weighted-equality} is illustrated by the
following metrics on the unit disk:
\[
 g_{z\bar z}=\frac1{(1-|z|^2)^2},\qquad
 h_{z\bar z}=\frac{a^2}{(1-a^2|z|^2)^2},\qquad 0<a<1.
\]
The curvature formula \eqref{eq:radial-curvature-identities} gives
$H_g=H_h=-2$.
The radial length to the boundary is infinite for $g$ and equals
$\sqrt2\,\operatorname{arctanh}(a)<\infty$ for $h$.
Thus $g$ is complete, $h$ is not, and $g\ne h$.
\end{remark}

\subsection{Complete surfaces and failure of rigidity}
We first construct a complete noncompact metric satisfying the
curvature bounds in part~(2) of
Corollary~\ref{cor:negative-weighted-equality}.

\begin{example}[A complete surface with negative curvature]
\label{ex:negative-inverse-square-surface}
For $b>0$, put $f_b(r)=r(1+r^2)^{b/2}$ and
$q_{\R}=dr^2+f_b(r)^2d\theta^2$ on $\R^2\setminus\{0\}$.
As in Example~\ref{ex:logarithmic-surface},
$f_b(r)/r$ is a smooth function of $r^2$ with value $1$ at zero,
so $q_{\R}$ extends smoothly across the origin.
Also $r$ is distance from the origin and the closed balls are
compact disks, hence $q_{\R}$ is complete.
Differentiation gives
\[
 \begin{aligned}
 f_b'(r)&=(1+r^2)^{b/2-1}[1+(1+b)r^2],\\
 f_b''(r)&=br(1+r^2)^{b/2-2}[3+(1+b)r^2].
 \end{aligned}
\]
Therefore
\[
 K(r)=-\frac{f_b''(r)}{f_b(r)}
 =-\frac{b[3+(1+b)r^2]}{(1+r^2)^2},
\]
with $K(0)=-3b$.
Equip the surface with the compatible complex structure described
in Example~\ref{ex:inverse-square-surface}, and let $q$ be its
Hermitian metric. Then $q$ is K\"ahler and
$H_q=K$ by \eqref{eq:real-holomorphic-sectional}.
Consequently there are $c_b,C_b>0$ such that
$c_b(1+r)^{-2}\le-H_q\le C_b(1+r)^{-2}$ everywhere.
This realizes the curvature bounds in part~(2) of
Corollary~\ref{cor:negative-weighted-equality} with $\alpha=0$
on a noncompact complex manifold of dimension one.
\end{example}

Corollary~\ref{cor:negative-classical} gives rigidity for complete
K\"ahler metrics with $H_g=H_h<0$ when $\dim_{\C}M\ge2$.
In complex dimension one, the following example shows that the
same curvature equality does not even imply uniform equivalence.

\begin{example}[Failure under weaker negative curvature bounds]
\label{ex:negative-common-curvature}
There are complete, nonisometric K\"ahler metrics
$\widetilde g,\widetilde h$ on $\C$, not uniformly equivalent, such
that $H_{\widetilde g}=H_{\widetilde h}<0$ and
\begin{equation}\label{eq:negative-window-counterexample}
 \frac{c_q}{(1+r_q)^3}\le-H_q\le\frac{C_q}{(1+r_q)^2},
 \qquad q=\widetilde g,\widetilde h,
\end{equation}
for constants $c_q,C_q>0$, where $r_q$ is distance from the origin.

Use the functions $u,f,G,K$ of Example~\ref{prop:larger-power-failure},
defined in \eqref{eq:explicit-ratio}--\eqref{eq:explicit-metrics},
with $s=|z|^2$ and $b=\int_0^\infty K(s)\,ds\in(1/8,1/4)$.
Here $K=G/(1-e^{-f})$ is the auxiliary function in
\eqref{eq:explicit-density}.
In the fixed global coordinate $z$, define
$\widetilde g_{z\bar z}=e^{-u}$ and
$\widetilde h_{z\bar z}=e^{-u-f}$.
These are smooth positive coefficients.
For a radial metric $q$ with coefficient $a(s)=e^{v(s)}$, the metric
$\widetilde q$ with coefficient $a(s)^{-1}=e^{-v(s)}$ satisfies
$H_{\widetilde q}=e^v(sv')'=-Q_q(\partial_z)$
by \eqref{eq:radial-curvature-identities}.
Thus \eqref{eq:explicit-quartic} yields
\begin{equation}\label{eq:reciprocal-negative-identity}
 H_{\widetilde g}=H_{\widetilde h}=-e^uK<0.
\end{equation}

By \eqref{eq:explicit-asymptotics},
$\widetilde g_{z\bar z}\asymp s^b$ and
$\widetilde h_{z\bar z}\asymp s^{b-1/8}$.
The radial distance formula in Example~\ref{prop:larger-power-failure}
therefore gives
\[
 r_{\widetilde g}\asymp s^{(1+b)/2},\qquad
 r_{\widetilde h}\asymp s^{(7/8+b)/2}.
\]
Both distances tend to infinity, so their sublevel sets are compact
and both metrics are complete.
Since $K(s)\sim s^{-9/8}/64$ and $e^u\asymp s^{-b}$, put
$\nu=9/8+b$ to obtain $-H_q\asymp s^{-\nu}$ for
$q=\widetilde g,\widetilde h$.
Expressing $s$ in terms of each metric's distance gives
\begin{equation}\label{eq:reciprocal-exponents}
 \begin{aligned}
 -H_{\widetilde g}&\asymp r_{\widetilde g}^{-\tau_1},
 &\tau_1&=\frac{2\nu}{1+b}
       =2+\frac{1}{4(1+b)},\\
 -H_{\widetilde h}&\asymp r_{\widetilde h}^{-\tau_2},
 &\tau_2&=\frac{2\nu}{7/8+b}
       =2+\frac{1}{2(7/8+b)}.
 \end{aligned}
\end{equation}
The bounds on $b$ imply
$2<\tau_1<\tau_2<3$, which proves
\eqref{eq:negative-window-counterexample} outside a compact disk.
On that disk, $-H_q$ is continuous and strictly positive, so
adjusting $c_q,C_q$ makes the bounds global.

Moreover,
\[
 \frac{\widetilde g_{z\bar z}}{\widetilde h_{z\bar z}}
 =e^{f(s)}\sim e^{c_f}s^{1/8}\longrightarrow\infty,
\]
so the two metrics are not uniformly equivalent.
For a radial metric $q$ with coefficient $a(s)$, writing
$z=\rho e^{\sqrt{-1}\theta}$ and $s=\rho^2$ gives the area measure
$dA_q=2a(s)\rho\,d\rho\,d\theta=a(s)\,ds\,d\theta$, as in
Example~\ref{prop:larger-power-failure}. Using $e^{-f}K=K-G$ and
$\int_0^\infty G\,ds=1/8$ from
Example~\ref{prop:larger-power-failure}, we obtain
\[
 \begin{aligned}
 \int_{\C}H_{\widetilde g}\,dA_{\widetilde g}
   &=-2\pi\int_0^\infty K(s)\,ds=-2\pi b,\\
 \int_{\C}H_{\widetilde h}\,dA_{\widetilde h}
   &=-2\pi\int_0^\infty(K-G)(s)\,ds=-2\pi(b-1/8).
 \end{aligned}
\]
Since isometries preserve Gaussian curvature and Riemannian area
measure, the different finite total curvatures show that the metrics
are not isometric.
\end{example}

Examples~\ref{prop:larger-power-failure}
and~\ref{ex:negative-common-curvature} give complete nonisometric
metrics on $\C$ satisfying $Q_g=Q_h>0$ and $H_g=H_h<0$,
respectively. The metrics in each pair are not uniformly equivalent,
although $c_q(1+r_q)^{-3}\le |H_q|\le C_q(1+r_q)^{-2}$ for $q=g,h$.
For each $2<p<3$, do complete nonisometric pairs exist on a Riemann
surface under $Q_g=Q_h>0$ and, separately, under $H_g=H_h<0$,
with $c_q(1+r_q)^{-p}\le |H_q|\le C_q(1+r_q)^{-2}$ for $q=g,h$?

If both bounds have order $(1+r_q)^{-p}$, then
Proposition~\ref{prop:profile-equivalence} gives uniform equivalence
under $Q_g=Q_h>0$ for $2<p<4$.
Under $Q_g=Q_h>0$, which weaker two-sided curvature bounds guarantee
uniform equivalence in arbitrary complex dimension, and which
curvature conditions force $g=h$?
The corresponding comparison and rigidity questions also arise
for complete metrics on Riemann surfaces with $H_g=H_h<0$.

\section*{Acknowledgements}
The authors thank Professor L. Ni for valuable comments on Schwarz
estimates and related suggestions, and Professors S. K. Wang, K. Wu and X. Y. Zhou for their encouragement.
This work was supported by the National Natural Science Foundation
of China (Grant No. 11901164) and the Young Backbone Teacher Fund
of Henan Polytechnic University (Grant No. 2025XQG-12).

\bigskip
\begingroup
\footnotesize
\raggedright
\setlength{\parindent}{0pt}
\setlength{\parskip}{0pt}

\Needspace{3\baselineskip}
\textsc{Pang Xu, School of Mathematical Sciences,
Guizhou Normal University, Guiyang 550025, China}\par
\nobreak
\textit{Email address:} \texttt{2531528680@qq.com}\par

\medskip
\Needspace{3\baselineskip}
\textsc{Sha Yao, School of Mathematics and Information Science,
Henan Polytechnic University, Jiaozuo 454003, China}\par
\nobreak
\textit{Email address:} \texttt{yaosha@hpu.edu.cn}\par

\medskip
\Needspace{3\baselineskip}
\textsc{Xin-An Ren, Department of Mathematics,
China University of Mining and Technology,
Xuzhou 221116, China}\par
\nobreak
\textit{Email address:} \texttt{renx@cumt.edu.cn}\par

\endgroup
\end{document}